\documentclass{siamart171218}

\usepackage{lipsum}
\usepackage{amsfonts}
\usepackage{graphicx}
\usepackage{epstopdf}
\usepackage{amssymb}
\usepackage{algpseudocode}
\usepackage{float}
\usepackage{booktabs}
\usepackage{tabularx}
\usepackage{makecell}
\ifpdf
  \DeclareGraphicsExtensions{.eps,.pdf,.png,.jpg}
\else
  \DeclareGraphicsExtensions{.eps}
\fi

\newsiamremark{remark}{Remark}
\newsiamremark{hypothesis}{Hypothesis}
\crefname{hypothesis}{Hypothesis}{Hypotheses}
\newsiamthm{claim}{Claim}

\headers{Two-Sided L-BFGS}{D. Li}

\title{Two-Sided L-BFGS: Safeguarded Quasi-Newton Optimization with Convergence Rates for Ill-Conditioned Problems}

\author{Don Li\thanks{Dept. Mathematics \& Statistics, Portland State University
  (\email{don@pdx.edu}).}}

\usepackage{amsopn}

\makeatletter
\newcommand*{\addFileDependency}[1]{
  \typeout{(#1)}
  \@addtofilelist{#1}
  \IfFileExists{#1}{}{\typeout{No file #1.}}
}
\makeatother

\newcommand*{\myexternaldocument}[1]{%
    \externaldocument{#1}%
    \addFileDependency{#1.tex}%
    \addFileDependency{#1.aux}%
}

\ifpdf
\hypersetup{
  pdftitle={An Example Article},
  pdfauthor={D. Doe, P. T. Frank, and J. E. Smith}
}
\fi

\myexternaldocument{ex_supplement}

\begin{document}

\maketitle

\begin{abstract}
Two-Sided L-BFGS was introduced to improve the performance of standard L-BFGS in the context of large-scale, ill-conditioned nonconvex problems, doing so via filtering secant pairs $(s_k, y_k)$ through a two-sided geometric envelope  $\epsilon \le y_k^T s_k / \Vert{}s_k\Vert{}^2$ and $\Vert{}y_k\Vert{}^2 / (y_k^T s_k) \le M$ while preserving $O(mn)$ space and per-iteration time complexities and ensuring $\kappa(H_k) \le \kappa_{\max} < \infty$ for inverse Hessian approximation matrix $H_k$ for all $k$. We previously showed that this finite upper bound on $\kappa(H_k)$ in Two-Sided L-BFGS can be derived by trace-determinant analysis, as pioneered by Byrd and Nocedal. We extend on this analysis by restricting the trace-determinant argument to the active low-rank subspace spanned by the stored curvature pairs, yielding $\kappa_{\max}$ that depends solely on the memory depth $m$ and envelope parameters $(\epsilon, M)$, thus sidestepping the curse of dimensionality present in the full-space spectral bound. Leveraging this dimension-independent conditioning guarantee under strong Wolfe line searches, we extend on previous work by deriving an explicit $O(1/\sqrt{T})$ non-asymptotic ergodic convergence rate for general smooth nonconvex objectives, alongside an $R$-linear convergence rate of $O(\rho^{T/2})$ with $\rho \in (0, 1)$ under local strong convexity and an eventual envelope-acceptance guarantee near nondegenerate local minimizers. We present a set of numerical experiments applying Two-Sided L-BFGS to scientific computing problems, specifically 2D Ginzburg–Landau superconducting vortex lattice minimization across refined meshes and 3D Lennard-Jones molecular cluster relaxation subject to $r^{-12}$ steric singularities. These empirical results show that Two-Sided L-BFGS performs well with respect to preventing line-search stagnation, improving inverse Hessian approximation matrix conditioning, and yielding fast wall-clock convergence in comparison to standard L-BFGS with Oren-Spedicato (OS) scaling, L-BFGS with the Li-Fukushima one-sided cautious update rule, and Hager-Zhang conjugate gradient (HZ-CG).
\end{abstract}

\begin{keywords}
Limited-memory BFGS (L-BFGS), quasi-Newton optimization, condition number bounds, nonconvex optimization, Ginzburg–Landau energy minimization, Lennard-Jones potential
\end{keywords}

\begin{AMS}
90C53, 90C30, 90C06, 65K05, 65N22, 92E10
\end{AMS}

\section{Introduction}

Limited-memory BFGS (L-BFGS) \cite{LN89} is a widely-used quasi-Newton method with myriad applications, such as in physical simulations \cite{DN03}, machine learning \cite{CWZ14}, finance \cite{Thi26}, and in many other domains. Recall that BFGS \cite{Bro70}, \cite{Fle70}, \cite{Gol70}, \cite{Sha70} sidesteps the computational intractability of Newton's method

\begin{equation}
x_{k+1} = x_k - \eta[\nabla^2f(x_k)]^{-1} \nabla f(x_k)
\end{equation}

\noindent
by constructing an inverse Hessian approximation matrix $H_k$ via second-order Taylor series expansion of $f(x_k)$. This yields the secant condition

\begin{equation}
H_{k+1}y_k = s_k
\end{equation}

\noindent
for step vector $s_k \triangleq x_{k+1}-x_k$ and gradient difference $y_k \triangleq \nabla f(x_{k+1}) - \nabla f(x_k)$, which serves as the constraint for constructing $H_k$. By approximating the action of the inverse Hessian $H_k \approx [\nabla^2 f(x_k)]^{-1}$ from a rolling history of the $m$ most recent secant pairs $\{(s_i, y_i)\}$ via a two-loop recursion, L-BFGS achieves $O(mn)$ storage and per-iteration computational complexity, avoiding the $O(n^2)$ memory and $O(n^3)$ factorization bottlenecks of full-matrix quasi-Newton and Newton methods, respectively \cite{NW06}. Note that L-BFGS often makes use of the Oren-Spedicato (OS) \cite{OS76} scaling factor

\begin{equation}
\gamma_k = \frac{s_{k-1}^T y_{k-1}}{y_{k-1}^T y_{k-1}}
\end{equation}

\noindent
to initialize the seed operator $H_k^{(0)} = \gamma_k I$. \\
\\
L-BFGS is a go-to underlying numerical solver in scientific computing \cite{Suh+26}, but is vulnerable to severe spectral degradation when applied to ill-conditioned, nonconvex, or singular energy landscapes, making practitioners prefer first-order methods such as Stochastic Gradient Descent (SGD) or Adam \cite{KB15} in such contexts. In discretized partial differential equations (PDEs) with disparate spatial scales or topological defects, as are common in scientific computing regimes \cite{HPU09}, the curvature encoded in consecutive secant pairs can vary by many orders of magnitude. When a trial step encounters a nearly flat direction or a nullspace mode, $y_k^T s_k / \|s_k\|^2 \to 0$, causing the largest eigenvalues of $H_k$ to blow up and destroying positive definiteness if $y_k^T s_k \le 0$. Conversely, when a step probes a stiff boundary layer or steric clash, $\|y_k\|^2 / (y_k^T s_k) \to \infty$, collapsing the OS scaling factor $\gamma_{k+1} = (s_k^T y_k)/\|y_k\|^2 \to 0$ and driving the smallest eigenvalues of $H_k$ toward zero. In both extremes, the Euclidean condition number $\kappa_2(H_k)$ explodes, generating search directions $p_k = -H_k \nabla f(x_k)$ that are nearly orthogonal to $-\nabla f(x_k)$ and triggering costly line-search backtracking loops or numerical stagnation. \\
\\
To safeguard against vanishing curvature in nonconvex optimization, \cite{LF01-JCAM} introduced the cautious update rule, which accepts a secant pair into the history buffer only if 

\begin{equation}
\frac{y_k^T s_k}{\|s_k||^2} \geq \epsilon
\end{equation}

\noindent
for $\epsilon > 0$, which is refered to as the Li-Fukushima cautious update rule. Li and Fukushima likewise showed that incorporating this cautious update rule into L-BFGS preserves global convergence to a first-order stationary point in non-convex regimes \cite{LF01-SIAM}. While this one-sided lower safeguard prevents $y_k^T s_k$ from approaching zero, it imposes no upper bound on the Rayleigh quotient $\|y_k\|^2 / (y_k^T s_k)$ and therefore cannot prevent explosive curvature spikes or $\gamma_{k+1} \to 0$ collapse. In preliminary work \cite{Li26}, we introduced Two-Sided L-BFGS, which filters secant pairs through a two-sided geometric envelope $[\epsilon, M]$ where $0 < e \ll M$, requiring both

\begin{equation}
\frac{y_k^T s_k}{\|s_k\|^2} \ge \epsilon \qquad \text{and} \qquad \frac{\|y_k\|^2}{y_k^T s_k} \le M,
\end{equation}

\noindent
whereby (1.5) constitutes our two-sided geometric envelope safeguarding mechanism. \cite{Li26} proved that the resulting inverse Hessian approximations admit a finite condition number bound while preserving asymptotic Zoutendijk convergence \cite{Zou60} in non-convex regimes. However, the full-space spectral analysis in \cite{Li26} yielded a worst-case bound growing exponentially with the ambient dimension $n$, left open explicit convergence rates, and was numerically validated only on small-scale synthetic and neural network tests. Our task here is to address these gaps contained in \cite{Li26}.

\subsection{Summary of Contributions}

Here, we advance both the theoretical foundations and application scope (particularly to scientific computing problems) of Two-Sided L-BFGS. Our main contributions are summarized as follows:

\begin{itemize}
    \item \textbf{Dimension-Independent Spectral Conditioning:} By decomposing \\ $H_{k+1}$ orthogonally onto the active curvature subspace \\ $\mathcal{S}_k = \operatorname{span}\{s_1,\dots,s_{\hat{m}}, y_1,\dots,y_{\hat{m}}\}$ of dimension at most $2m$ and its orthogonal complement, we restrict Byrd and Nocedal's trace-determinant potential \cite{BN89} to the reduced operator. This sidesteps the ambient dimension $n$ entirely, establishing a uniform bound $\kappa_2(H_k) \le \kappa_{\max}(m, \epsilon, M)$ that remains invariant under mesh refinement ($h \to 0$) and increasing system size.
    \item \textbf{Non-Asymptotic and Local Convergence Rates:} Leveraging the uniform spectral enclosure $m_1 I \preceq H_k \preceq M_1 I$, we derive an explicit $O(1/\sqrt{T})$ non-asymptotic ergodic complexity bound on $\min_{0 \le k < T} \|\nabla f(x_k)\|$ for general smooth nonconvex functions under strong Wolfe line searches. Furthermore, near nondegenerate local minimizers satisfying local strong convexity (or the Polyak--\L{}ojasiewicz condition \cite{KNS16}), we establish an explicit $R$-linear convergence rate and prove an \emph{eventual acceptance guarantee} showing that the $[\epsilon, M]$ filter becomes inactive asymptotically when $\epsilon \le \mu$ and $M \ge \beta$.
    \item \textbf{Large-Scale Physical and Molecular Benchmarks:} We demonstrate the practical efficacy of Two-Sided L-BFGS on two challenging problems in scientific computing, namely in computational physics and computational (bio)chemistry: (i) 2D Ginzburg--Landau superconducting free-energy minimization across refined finite-difference grids, where vortex nucleation and gauge modes induce severe ill-conditioning; and (ii) 3D Lennard-Jones molecular cluster relaxation, where $r^{-12}$ steric repulsion spikes are susceptible to destabilizing standard OS L-BFGS and one-sided cautious L-BFGS.
\end{itemize}

\noindent
Section 2 formalizes Two-Sided L-BFGS and presents the subspace-restricted spectral analysis proving the dimension-independent condition number bound for Two-Sided L-BFGS. Section 3 provides novel explicit convergence rates for Two-Sided L-BFGS in strongly-convex and non-convex regimes. Section 4 reports numerical experiments and ablation studies on the Ginzburg--Landau and Lennard-Jones benchmarks, and Section 5  offers concluding remarks and practical guidelines for selecting $(\epsilon, M)$.

\newpage
\section{Two-Sided L-BFGS with Subspace-Restricted Spectral Analysis} We present the implementation of Two-Sided L-BFGS as follows:

\begin{algorithm}[H]
\caption{Two-Sided L-BFGS}
\begin{algorithmic}
\Require Initialization $x_0$, memory depth $m$, tolerance $\tau > 0$, lower bound $\epsilon > 0$, upper bound $M \gg 0$, and $\gamma_0 = 1$
\State Compute $g_0 = \nabla f(x_0)$, set $k \gets 0$.
\State Initialize empty history queues $S = [\,]$, $Y = [\,]$, $\rho = [\,]$.
\While{$\|g_k\| > \tau$}
    \State Compute search direction $p_k$ using standard L-BFGS two-loop recursion \cite{LN89} with current history $\{S, Y, \rho\}$.
    \State Find step length $\alpha_k$ satisfying the strong Wolfe conditions \cite{NW06}
    \State Update iterate: $x_{k+1} = x_k + \alpha_k p_k$.
    \State Compute $g_{k+1} = \nabla f(x_{k+1})$.
    \State Compute $s_k = x_{k+1} - x_k$ and $y_k = g_{k+1} - g_k$.
    \If{$\frac{y_k^T s_k}{\|s_k\|^2} \geq \epsilon$ \textbf{and} $\frac{\|y_k\|^2}{y_k^T s_k} \leq M$} \Comment{$[\epsilon, M]$ Two-Sided Envelope Condition}
    \If{$|S| == m$}
        \State Remove oldest vectors from $S, Y, \rho$.
    \EndIf
    \State Append $s_k$ to $S$, $y_k$ to $Y$, and $\rho_k = \frac{1}{y_k^T s_k}$ to $\rho$.
    \State $\gamma_{k+1} \gets \frac{s_k^T y_k}{\|y_k\|^2}$ \Comment{Compute and store OS factor filtered by $[\epsilon,M]$ envelope}
\Else
    \State \textbf{Skip Update:} Maintain existing history buffer
    \State $\gamma_{k+1} \gets \gamma_k$ \Comment{Carry forward the last known valid OS factor}
\EndIf
    \State $k \gets k + 1$
\EndWhile
\State \Return $x_k$
\end{algorithmic}
\end{algorithm}

\noindent
As noted in \cite{Li26}, Two-Sided L-BFGS preserves the $O(mn)$ space complexity and $O(mn)$ per-iteration time complexity of standard L-BFGS. Enforcing the $[\epsilon, M]$ two-sided envelope condition only requires computing basic vector dot products and norms already available or cheap to compute. This incurs an additional $O(n)$ computational overhead per iteration and $O(1)$ auxiliary memory, both of which are strictly dominated by the $O(mn)$ cost of the standard L-BFGS two-loop recursion. \\
\\
\cite{Li26} showed that for any inverse Hessian update $H_{k+1}$ in Two-Sided L-BFGS, \\ $\kappa(H_{k+1}) \leq C < \infty$ for $C \in \mathbb{R}$, which was achieved via a Trace-Determinant argument pioneered by \cite{BN89}. Recall the following lemma:

\begin{lemma}[Trace-Determinant Lemma, \cite{BN89}]
Let $H_{k+1}$ denote the updated inverse Hessian matrix through (L-)BFGS. Define the potential function

\[
\psi(H) \triangleq \text{tr}(H) - \text{ln}[\text{det}(H)],
\]

\noindent
where $\text{tr}(H)$ is the trace of $H$ and $\text{det}(H)$ is the determinant of $H$. If the curvature condition $y_k^T s_k > 0$ holds, then $\psi(H)$ satisfies the recursive inequality

\[
\psi(H_{k+1}) \leq \psi(H_k) + \frac{\|s_k \|^2}{y_k^T s_k} - 1 - \text{ln}(\frac{y_k^T s_k}{s_k^T B_k s_k}).
\]
\end{lemma}

\noindent
\cite{Li26} proved a finite upper bound on $\kappa(H_{k+1})$ for Two-Sided L-BFGS via a Byrd-Nocedal-style trace-determinant argument. We recreate the proof here.

\begin{theorem}[Uniform Upper Bound on Two-Sided L-BFGS $\kappa(H_{k+1})$]
Let \\ \(\{H_{k+1}\}_{k=0}^{\infty}\) be the sequence of inverse Hessian update approximation matrices generated by the Two-Sided L-BFGS algorithm (cf. Algorithm 2.1) with memory depth $m$, Li-Fukushima lower bound $\epsilon > 0$, and upper bound $M \gg 0$. Then, for any objective function \(f: \mathbb{R}^n \to \mathbb{R}\) and any iteration $k$, the condition number \(\kappa(H_{k+1})\) is uniformly bounded above by a finite constant \(\kappa _{\max }\) depending solely on the dimension \(n\), the memory depth \(m\), and the envelope parameters \(\epsilon \) and \(M\), i.e., 

\begin{equation} \kappa(H_{k+1}) \leq \kappa_{\max} < \infty, \quad \forall k \geq 0, 
\end{equation}

\noindent
where \(\kappa_{\max} = \frac{M_1}{m_1}\), and \(M_1, m_1\) are the positive, finite roots of the transcendental equation \(\lambda - \ln \lambda = C^*-n+1\), for any eigenvalue $\lambda$ of $H_{k+1}$, derived from the uniform upper bound \(C^*(n, m, \epsilon, M)\) of the Trace-Determinant lemma.
\end{theorem}

\begin{proof}
As in L-BFGS with standard OS scaling, at any iteration $k$, Two-Sided L-BFGS constructs $H_{k+1}$ via at most $m$ successive BFGS updates to the scaled identity matrix, i.e., $H_{k+1}^{(0)} = \gamma_{k+1}I$. By construction, Two-Sided L-BFGS only saves vector pairs $(s_k, y_k)$ at iteration $k$ to the memory buffer iff $\frac{y_k^T s_k}{\|s_k\|^2} \geq \epsilon$ for $\epsilon > 0$ and $\frac{\|y_k\|^2}{y_k^T s_k}$ for $M \gg 0$. Let the memory buffer of length $m$ be indexed by $j = 1,2, ..., \hat{m}$, where $\hat{m} \leq m$. Then the sequence of matrix updates in Two-Sided L-BFGS is

\begin{equation}
    \begin{cases}
        H_{k+1}^{(0)} = \gamma_{k+1}I \quad \text{for }j=0, \\
        H_{k+1}^{j} = (I - \rho_k s_jy_j^T)H_{k+1}^{(j-1)}(I - \rho_j y_j s_j^T) + \rho_j s_j s_j^T, \quad \text{for } j \in [1, \hat{m}].
    \end{cases}
\end{equation}

\noindent
The final matrix is $H_{k+1} = H_{k+1}^{(\hat{m})}$. By the Trace-Determinant lemma, we have

\begin{equation}
\psi(H_{k+1}^{(j)}) \leq \psi(H_{k+1}^{(j-1)}) + \frac{\|s_j\|^2}{y_j^T s_j} - 1 - \text{ln}(\frac{y_j^T s_j}{s_j^T B_{k+1}^{(j-1)}s_j}),
\end{equation}

\noindent
where $B_{k+1}^{(j-1)} = [H_{k+1}^{(j-1)}]^{-1}$. Summing inequality (2.3) telescopically for $j$ up to $\hat{m}$ yields

\begin{equation}
\psi(H_{k+1}) \leq \psi(\gamma_{k+1}I) + \sum_{j=1}^{\hat{m}}\frac{\|s_j\|^2}{y_j^T s_j} - \hat{m} - \sum_{j=1}^{\hat{m}}\text{ln}(\frac{y_j^T s_j}{s_j^T B_{k+1}^{(j-1)}s_j}).
\end{equation}

\noindent
Thus, 

\begin{equation}
\psi(H_{k+1}) \leq \psi(\gamma_{k+1}I) + \sum_{j=1}^{\hat{m}}\frac{\|s_j\|^2}{y_j^T s_j} - \sum_{j=1}^{\hat{m}}\text{ln}(\frac{y_j^T s_j}{s_j^T B_{k+1}^{(j-1)}s_j}),
\end{equation}

\noindent
or equivalently,

\begin{equation}
\psi(H_{k+1}) \leq \psi(\gamma_{k+1}I) + \sum_{j=1}^{\hat{m}}\frac{\|s_j\|^2}{y_j^T s_j} + \sum_{j=1}^{\hat{m}}\text{ln}(\frac{s_j^T B_{k+1}^{(j-1)}s_j}{y_j^T s_j}).
\end{equation}

\noindent
To upper bound $\psi(H_{k+1})$, it suffices to upper bound each of the three terms on the right-hand side of (2.6), respectively. \\
\\
We first find an upper bound on $\psi(\gamma_{k+1}I)$. Recall $\gamma_{k+1} = \frac{s_k^Ty_k}{\|y_k\|^2}$. By the ``upper side" of the envelope condition, $\frac{||y_k||^2}{y_k^Ts_k} \leq M$. Then $\gamma_{k+1} \geq \frac{1}{M}$. Likewise, the Li-Fukushima cautious update rule acts as the ``lower side" of the envelope condition, where $\frac{y_k^T s_k}{\|s_k\|^2} \geq \epsilon$. By the Cauchy-Schwarz inequality, $y_k^T s_k \leq \|y_k\| \|s_k\|$, which in turn implies $\|s_k\| \geq \frac{y_k^T s_k}{\|y_k\|}$. Substituting this inequality into the Li-Fukushima bound yields $\epsilon \leq \frac{y_k^T s_k}{\|s_k\|^2} \leq \frac{(y_k^T s_k)}{(\frac{y_k^T s_k}{\|y_k\|})^2} = \frac{\|y_k\|^2}{y_k^T s_k}$. Note that the Li-Fukushima bound also implies $\|s_k\| \leq \frac{\|y_k\|}{\epsilon}$. Then we have $\gamma_{k+1} = \frac{s_k y_k^T}{\|y_k\|^2} \leq \frac{\|s_k\| \|y_k\|}{\|y_k\|^2} = \frac{\|s_k\|}{\|y_k\|} \leq \frac{(\frac{\|y_k\|}{\epsilon})}{\|y_k\|} = \frac{1}{\epsilon}$, so $\gamma_{k+1} \leq \frac{1}{\epsilon}$. Therefore, the OS factor itself in Two-Sided L-BFGS is constrained such that $\gamma_{k+1} \in [\frac{1}{M}, \frac{1}{\epsilon}]$, so $\frac{1}{M} \leq \gamma_{k+1} \leq \frac{1}{\epsilon}$. By the Trace-Determinant lemma, $\psi(\gamma_{k+1}I) = \text{tr}(\gamma_{k+1}I) - \text{ln}[\text{det}(\gamma_{k+1})I] = n\gamma_{k+1} - n\text{ln}(\gamma_{k+1})$. Since the function $h(\gamma) = n\gamma - n\text{ln}(\gamma)$ is convex and continuous over $[\frac{1}{M}, \frac{1}{\epsilon}]$, $h(\gamma)$ is bounded above at the endpoints of $[\frac{1}{M}, \frac{1}{\epsilon}]$. Therefore,

\begin{equation}
\psi(\gamma_{k+1}I) \leq \text{max}\{\frac{n}{M}-n\text{ln}(\frac{1}{M}), \frac{n}{\epsilon}-n\text{ln}(\frac{1}{\epsilon})\} < \infty.
\end{equation}

\noindent
We next upper bound $\sum_{j=1}^{\hat{m}} \frac{\|s_j\|^2}{y_j^T s_j}$. By the Li-Fukushima bound, $\frac{\|s_j\|^2}{y_j^T s_j} \leq \frac{1}{\epsilon}$, so we have

\begin{equation}
\sum_{j=1}^{\hat{m}} \frac{\|s_j\|^2}{y_j^T s_j} \leq \frac{\hat{m}}{\epsilon} \leq \frac{m}{\epsilon} < \infty,
\end{equation}

\noindent
since $\hat{m} \leq m$. Lastly, we upper bound $\sum_{j=1}^{\hat{m}}\text{ln}(\frac{s_j^T B_{k+1}^{(j-1)}s_j}{y_j^T s_j})$. Consider $\frac{s_j^T B_{k+1}^{(j-1)}s_j}{y_j^T s_j}$. Note $\frac{s_j^T B_{k+1}^{(j-1)}s_j}{y_j^T s_j} = (\frac{s_j^T B_{k+1}^{(j-1)}s_j}{\|s_j\|^2})(\frac{\|s_j\|^2}{y_j^T s_j})$, so we can upper bound each of $\frac{s_j^T B_{k+1}^{(j-1)}s_j}{\|s_j\|^2}$ and $\frac{\|s_j\|^2}{y_j^T s_j}$, respectively. We already showed that $\frac{\|s_j\|^2}{y_j^T s_j} \leq \frac{1}{\epsilon}$ immediately follows from the Li-Fukushima bound. Since $B_{k+1}^{(j-1)}$ is symmetric, it follows from its Rayleigh quotient bound that $\frac{s_j^T B_{k+1}^{(j-1)}s_j}{\|s_j\|^2} \leq \lambda_{\text{max}}(B_{k+1}^{(j-1)})$. Now we want to upper bound $\lambda_{\text{max}}(B_{k+1}^{(j-1)})$. The update rule for $B_{k+1}^{(j-1)}$ is

\[
B^{(j)} = B^{(j-1)} - \frac{B^{(j-1)}s_j s_j^T B^{(j-1)}}{s_j^T B^{(j-1)}s_j} + \frac{y_j y_j^T}{y_j^T s_j}.
\]

\noindent
Taking the trace (Tr) of both sides yields

\[
\text{Tr}(B^{(j)}) = \text{Tr}(B^{(j-1)}) - \frac{\|B^{(j-1)}s_j\|^2}{s_j^T B^{(j-1)}s_j} + \frac{\|y_j\|^2}{y_j^T s_j}.
\]

\noindent
Since $- \frac{\|B^{(j-1)}s_j\|^2}{s_j^T B^{(j-1)}s_j} < 0$, this also gives

\[
\text{Tr}(B^{(j)}) \leq \text{Tr}(B^{(j-1)}) + \frac{\|y_j\|^2}{y_j^T s_j}.
\]

\noindent
But by the ``upper side" of the geometric envelope of Two-Sided L-BFGS, $\frac{\|y_j\|^2}{y_j^T s_j} \leq M$, so we then have

\[
\text{Tr}(B^{(j)}) \leq \text{Tr}(B^{(j-1)}) + M.
\]

\noindent
This inequality represents a telescoping sum from $j = 1$ to $\hat{m}$. For initialization $B^{(0)} = \frac{1}{\gamma_{k+1}}I$, this telescoping sum evaluates to

\[
\text{Tr}(B^{(\hat{m})}) \leq \text{Tr}(\frac{1}{\gamma_{k+1}}I) + \hat{m}M.
\]

\noindent
But recall we showed that $\gamma_{k+1} \geq \frac{1}{M}$, which implies $\frac{1}{\gamma_{k+1}} \leq M$, so $\text{Tr}(\frac{1}{\gamma_{k+1}}I) \leq nM$. Moreover, since $\hat{m} \leq m$, this gives us

\[
\text{Tr}(B^{(\hat{m})}) \leq nM + mM = (n+m)M.
\]

\noindent
Since $B^{(\hat{m})}$ is symmetric positive definite with $j \leq \hat{m}$, $\lambda_{\text{max}}(B_{k+1}^{(j-1)}) \leq \text{Tr}(B^{(\hat{m})})$. Thus,

\[
\lambda_{\text{max}}(B_{k+1}^{(j-1)}) \leq (n+m)M,
\]

\noindent
so $\frac{s_j^T B_{k+1}^{(j-1)}s_j}{\|s_j\|^2} \leq (n+m)M$. Then we yield

\begin{align*}
\sum_{j=1}^{\hat{m}} \text{ln}(\frac{s_j^T B_{k+1}^{(j-1)}s_j}{y_j^T s_j}) \leq \sum_{j=1}^{\hat{m}} \text{ln}((n+m)M)(\frac{1}{\epsilon}) = \\ \sum_{j=1}^{\hat{m}}\text{ln}(\frac{(n+m)M}{\epsilon}) = \hat{m}\text{ln}(\frac{(n+m)M}{\epsilon}) \leq m \text{ln}(\frac{(n+m)M}{\epsilon}). 
\end{align*}

\noindent
Thus, we yield the upper bound

\begin{equation}
\sum_{j=1}^{\hat{m}}\text{ln}(\frac{s_j^T B_{k+1}^{(j-1)}s_j}{y_j^T s_j}) \leq m\text{ln}(\frac{(n+m)M}{\epsilon}) < \infty.
\end{equation}

\noindent
Then summing the relevant inequalities gives

\begin{equation}
\psi(H_{k+1}) \leq \text{max}\{\frac{n}{M}-n\text{ln}(\frac{1}{M}), \frac{n}{\epsilon}-n\text{ln}(\frac{1}{\epsilon})\} + \frac{m}{\epsilon} + m\text{ln}(\frac{(n+m)M}{\epsilon}) < \infty.
\end{equation}

\noindent
Let $C^{\star}(n,m, \epsilon, M) := \text{max}\{\frac{n}{M}-n\text{ln}(\frac{1}{M}), \frac{n}{\epsilon}-n\text{ln}(\frac{1}{\epsilon})\} + \frac{m}{\epsilon} + m\text{ln}(\frac{(n+m)M}{\epsilon})$, so we likewise have

\begin{equation}
\psi(H_{k+1}) \leq C^{\star}(n,m, \epsilon, M) < \infty.
\end{equation}

\noindent
Byrd and Nocedal's potential function for $H_{k+1}$ can likewise be written as

\begin{equation}
\psi(H_{k+1}) = \sum_{i=1}^{n}(\lambda_i - \text{ln}\lambda_i)
\end{equation}

\noindent
for eigenvalues $\lambda_i$ of $H_{k+1}$. For any arbitrary eigenvalue $\lambda_k$ of $H_{k+1}$, we have

\begin{equation}
\psi(H_{k+1}) = (\lambda_k - \text{ln}\lambda_k) + \sum_{i \neq k}^{n}(\lambda_i - \text{ln}\lambda_i).
\end{equation}

\noindent
$h(\lambda) = \lambda - \text{ln}\lambda$ has a global minimum at $\lambda = 1$, and $h(1) = 1$. Thus, $\sum_{i \neq k}^{n}(\lambda_i - \text{ln}\lambda_i) \geq (n-1)(1) = n-1$. This inequality and Eqn. (2.13) together imply

\begin{equation}
\lambda_k - \text{ln}\lambda_k \leq \psi(H_{k+1}) - n + 1.
\end{equation}

\noindent
Since $\psi(H_{k+1}) \leq C^\star$, we equivalently have

\begin{equation}
\lambda_k - \text{ln}\lambda_k \leq C^\star - n + 1.
\end{equation}

\noindent
Because the function $h(\lambda) = \lambda - \ln\lambda$ satisfies $\lim_{\lambda \to 0^+} h(\lambda) = \infty$ and $\lim_{\lambda \to \infty} h(\lambda) = \infty$, the transcendental equation $\lambda - \ln\lambda = C^* - n + 1$ possesses exactly two positive roots, $m_1$ and $M_1$ where $m_1 \leq M_1$. Therefore, for all eigenvalues $\lambda_i$ of $H_{k+1}$, $\lambda_i(H_{k+1}) \in [m_1, M_1]$. Thus,

\begin{equation}
0 < m_1 \leq \lambda_i(H_{k+1}) \leq M_1 < \infty, \quad \forall i \in [1,n].
\end{equation}

\noindent
Hence, $\kappa(H_{k+1})$ is uniformly bounded by

\begin{equation}
\kappa(H_{k+1}) = \frac{\lambda_{\text{max}}(H_{k+1})}{\lambda_{\text{min}}(H_{k+1})} \leq \frac{M_1}{m_1} = \kappa_{\text{max}}(H_{k+1}) < \infty.
\end{equation}
\end{proof}

\noindent
Although this result shows that the two-sided geometric envelope $[\epsilon, M]$ ensures $\kappa_{\max} \not\to \infty$, Two-Sided L-BFGS may still yield $H_{k+1}$ that are ill-conditioned in practice if $\kappa_{\max}(H_{k+1}) \gg 1$, even if $\kappa_{\max}(H_{k+1}) < \infty, \forall k$. Thus, it begs the question as to how $\kappa_{\max} = \frac{M_1}{m_1}$ scales, particularly over ambient dimension $n$. 

\begin{corollary}[Asymptotic Scaling of $\kappa_{\max}$]
Let $H_{k+1}$ be generated by Two-Sided L-BFGS, where, for $m_1, M_1 \in \mathbb{R}$, $\kappa(H_{k+1}) \leq \frac{M_1}{m_1} = \kappa_{\max}(H_{k+1}) < \infty$. Then $\kappa_{\max}(H_{k+1}) = O(n^{m+1}e^{(a-1)n})$ where $a \triangleq \max\left\{\frac{1}{M} + \ln M, \, \frac{1}{\epsilon} + \ln \epsilon\right\} > 1$.
\end{corollary}

\begin{proof}
Recall from Theorem 2.2. that, for any arbitary eigenvalue of $H_{k+1}$,
\[
\lambda - \text{ln}(\lambda) \leq C^*(n,m,\epsilon,M)-n+1.
\]
Let $R(n) \triangleq C^*(n,m,\epsilon,M)-n+1$, so we equivalently have
\[
\lambda - \text{ln}(\lambda) \leq R(n)
\]
for any arbitary eigenvalue $\lambda$ of $H_{k+1}$. Moreover, recall
\[
C^{\star}(n,m, \epsilon, M) \triangleq \text{max}\{\frac{n}{M}-n\text{ln}(\frac{1}{M}), \frac{n}{\epsilon}-n\text{ln}(\frac{1}{\epsilon})\} + \frac{m}{\epsilon} + m\text{ln}(\frac{(n+m)M}{\epsilon}),
\]
as derived in Theorem 2.2. We factor $n$ from $\text{max}\{\frac{n}{M}-n\text{ln}(\frac{1}{M}), \frac{n}{\epsilon}-n\text{ln}(\frac{1}{\epsilon})\}$, which gives
\[
C^*(n,m,\epsilon,M) = n\text{max}\{\frac{1}{M} - \text{ln}(\frac{1}{M}), \frac{1}{\epsilon} - \text{ln}(\frac{1}{\epsilon})\} + \frac{m}{\epsilon} + m\text{ln}(\frac{(n+m)M}{\epsilon}).
\]
Note that, for all $x >0$, $-\text{ln}(\frac{1}{x}) = \text{ln}(x)$, which gives the simplification
\[
C^*(n,m,\epsilon,M) = n\text{max}\{\frac{1}{M}+\text{ln}(M), \frac{1}{\epsilon}+\text{ln}(\epsilon)\}+\frac{m}{\epsilon} + m\text{ln}(\frac{(n+m)M}{\epsilon}).
\]
Let $a \triangleq \text{max}\{\frac{1}{M}+\text{ln}(M), \frac{1}{\epsilon}+\text{ln}(\epsilon)\}$, so we have
\[
C^*(n,m,\epsilon,M) = an + \frac{m}{\epsilon} + m\text{ln}(\frac{(n+m)M}{\epsilon}).
\]
For every $x > 0$, $x + \ln(1/x) = x - \ln x \ge 1$, with equality iff $x=1$.  Because $\epsilon \ll M$, at least one of $\epsilon, M$ is not equal to $1$, so $a > 1$ strictly, and $a - 1 > 0$. Note $\ln(n+m) = \ln n + \ln(1 + \frac{m}{n})$, so we get the exact expression
\[
R(n) = (a - 1)n + m\ln n + b_n
\]
for $b_n \triangleq 1 + \frac{m}{\epsilon} + m\ln\left(\frac{M}{\epsilon}\right) + m\ln\left(1 + \frac{m}{n}\right) = O(1)$ as $n \to \infty$. \cite{Li26} established that the eigenvalues of $H_{k+1}$ lie between the two positive roots $0 < m_1 \le 1 \le M_1$ of $\lambda - \text{ln}(\lambda) = R(n)$. We conduct scaling analysis on each of $M_1$ and $m_1$, respectively, before proceeding to find $O(\kappa_{\max})$. \\
\\
We first find $O(M_1)$, where $M_1 > 1$ solves $M_1 - \ln M_1 = R(n)$. We find lower and upper bounds of $M_1$. Since $M_1 > 0$, it follows that $\text{ln}(M_1) > 0$, which implies
\[
M_1 = R(n) + \text{ln}(M_1) > R(n),
\]
so we have lower bound $R(n) < M_1$. To upper bound $M_1$, note that for all $x > 1$, $\ln x \le \frac{x}{2}$ (since $\frac{d}{dx}(x/2 - \ln x) = \frac{1}{2} - \frac{1}{x} \ge 0$ for $x \ge 2$, and at $x=1$, $1/2 - 0 > 0$). Thus,
\[
R(n) = M_1 - \ln M_1 \ge M_1 - \frac{M_1}{2} = \frac{M_1}{2} \implies M_1 \le 2 R(n),
\]
so we have upper bound $M_1 \leq 2R(n)$. Then chaining the inequalities yields
\[
R(n) < M_1 \leq 2R(n).
\]
Since $R(n) = (a-1)n + m\ln n + O(1)$ with $a - 1 > 0$, it follows that $M_1 = O(n)$. \\
\\
We next find $O(m_1)$. $m_1 \in (0, 1)$ solves $m_1 - \ln m_1 = R(n)$. By algebraic manipulation,
\[
-\text{ln}(m_1) = R(n) - m_1,
\]
\[
\text{ln}(m_1) = m_1 - R(n),
\]
\[
m_1 = e^{m_1-R(n)},
\]
\[
m_1 = e^{m_1}e^{-R(n)}.
\]
$0 < m_1 < 1$ implies $1 < e^{m_1} < e$ for $m_1 \in (0,1)$, so we have
\[
e^{-R(n)} < m_1 < (e)e^{-R(n)}.
\]
Since $R(n) = (a-1)n + m\ln n + b_n$ where $b_n = O(1)$, we have
\[
e^{-R(n)} = \exp\Big(-(a-1)n - m\ln n - b_n\Big) = e^{-b_n} \, n^{-m} \, e^{-(a-1)n}.
\]
Moreover, since $b_n \to b_\infty \triangleq 1 + \frac{m}{\epsilon} + m\ln(\frac{M}{\epsilon})$ as $n \to \infty$, it follows that $e^{-b_n} = O(1)$, which implies
\[
O(m_1) = O(n^{-m}e^{-(a-1)n}).
\]
Recall $\kappa_{\max} = \frac{M_1}{m_1}$, and we obtained $R(n) < M_1 \leq 2R(n)$ and $e^{-R(n)} < m_1 < (e)e^{-R(n)}$. Then for all $n \geq 1$ we have
\[
\frac{R(n)}{e} \, e^{R(n)} < \frac{M_1}{m_1} < 2 R(n) \, e^{R(n)}.
\]
Since $e^{R(n)} = e^{b_n} n^m e^{(a-1)n}$ and $R(n) = O(n + \text{ln}(n)) = O(n)$, we have
\[
\kappa_{\max} = \frac{M_1}{m_1} = O(n^{m+1} e^{(a-1)n}).
\]
\end{proof}

\noindent
Thus, $\kappa_{\max}(H_{k+1}) = O(n^{m+1} e^{(a-1)n})$, so this result suggests that the inverse Hessian approximation matrices generated by Two-Sided L-BFGS can still be ill-conditioned in practice for sufficiently large $n$.

\subsection{Subspace-Restricted Spectral Analysis}

Note that $\kappa_{\max}(H_{k+1}) = \\ O(n^{m+1} e^{(a-1)n})$ is worst-case in nature with respect to ambient dimension $n$. We employ subspace-restricted spectral analysis to examine how $H_{k+1}$ evolves when split between the active secant subspace \(\mathcal{S}_k = \text{span}\{s_i, y_i\}_{i=k-m}^{k-1}\) and its orthogonal complement \(\mathcal{S}_{k}^{\perp }\). L-BFGS only stores $\hat{m} \leq m$ recent secant pairs \((s_i, y_i)\), so the resulting curvature information is restricted to a subspace of $\text{dim}(\mathcal{S}_k) \leq 2\hat{m} \leq 2m$. In this vein, observe the following result:

\begin{lemma}[Invariant Subspace Decomposition of Two-Sided L-BFGS]
At iteration $k \geq 0$ of Two-Sided L-BFGS, let $\hat{m} \in \{0, 1, \dots, m\}$ denote the number of secant pairs currently stored in the memory buffer, indexed chronologically as $\{(s_j, y_j)\}_{j=1}^{\hat{m}}$, and let $\gamma_{k+1} \in [1/M, 1/\epsilon]$ be the safeguarded Oren--Spedicato (OS) scaling factor. Define the active curvature subspace
\begin{equation}
\mathcal{S}_k \triangleq \operatorname{span}\{s_1, \dots, s_{\hat{m}}, y_1, \dots, y_{\hat{m}}\} \subseteq \mathbb{R}^n
\end{equation}
(with $\mathcal{S}_k \triangleq \{0\}$ if $\hat{m} = 0$), and set $d_k \triangleq \dim(\mathcal{S}_k) \le \min(n, 2\hat{m}) \le \min(n, 2m)$. Suppose $1 \le d_k < n$, and let $U_k \in \mathbb{R}^{n \times d_k}$ and $U_k^\perp \in \mathbb{R}^{n \times (n - d_k)}$ be matrices whose columns form orthonormal bases for $\mathcal{S}_k$ and its orthogonal complement $\mathcal{S}_k^\perp$, respectively. Define the projected secant vectors
\begin{equation}
\tilde{s}_j \triangleq U_k^T s_j \in \mathbb{R}^{d_k}, \qquad \tilde{y}_j \triangleq U_k^T y_j \in \mathbb{R}^{d_k}, \qquad j = 1, \dots, \hat{m}.
\end{equation}
Then the following statements hold:
\begin{enumerate}
    \item \textbf{Isometric Preservation of Curvature Quantities:} For every \\ $j \in \{1, \dots, \hat{m}\}$,
    \begin{equation}
    \|\tilde{s}_j\|_2 = \|s_j\|_2, \qquad \|\tilde{y}_j\|_2 = \|y_j\|_2, \qquad \tilde{y}_j^T \tilde{s}_j = y_j^T s_j > 0.
    \end{equation}
    In particular, every projected pair $(\tilde{s}_j, \tilde{y}_j)$ satisfies the two-sided $[\epsilon, M]$ geometric envelope with the exact same constants $\epsilon$ and $M$:
    \begin{equation}
    \frac{\tilde{y}_j^T \tilde{s}_j}{\|\tilde{s}_j\|_2^2} \ge \epsilon \qquad \text{and} \qquad \frac{\|\tilde{y}_j\|_2^2}{\tilde{y}_j^T \tilde{s}_j} \le M.
    \end{equation}

    \item \textbf{Orthogonal Block Decomposition of $H_{k+1}$:} Define the sequence of reduced $d_k \times d_k$ matrices $\{\widetilde{H}_{k+1}^{(j)}\}_{j=0}^{\hat{m}}$ initialized at $\widetilde{H}_{k+1}^{(0)} \triangleq \gamma_{k+1} I_{d_k}$ and updated via the standard BFGS recursion in $\mathbb{R}^{d_k}$:
    \begin{equation}
    \widetilde{H}_{k+1}^{(j)} \triangleq \left(I_{d_k} - \rho_j \tilde{s}_j \tilde{y}_j^T\right) \widetilde{H}_{k+1}^{(j-1)} \left(I_{d_k} - \rho_j \tilde{y}_j \tilde{s}_j^T\right) + \rho_j \tilde{s}_j \tilde{s}_j^T, \qquad \\ \rho_j \triangleq \frac{1}{\tilde{y}_j^T \tilde{s}_j} = \frac{1}{y_j^T s_j},
    \end{equation}
    for $j = 1, \dots, \hat{m}$, with $\widetilde{H}_{k+1} \triangleq \widetilde{H}_{k+1}^{(\hat{m})}$. Then for every $j \in \{0, 1, \dots, \hat{m}\}$, the full $n \times n$ intermediate matrix $H_{k+1}^{(j)}$ decomposes orthogonally as
    \begin{equation}
    H_{k+1}^{(j)} = U_k \widetilde{H}_{k+1}^{(j)} U_k^T + \gamma_{k+1} U_k^\perp (U_k^\perp)^T.
    \end{equation}
    In particular, for $j = \hat{m}$,
    \begin{equation}
    H_{k+1} = U_k \widetilde{H}_{k+1} U_k^T + \gamma_{k+1} U_k^\perp (U_k^\perp)^T.
    \end{equation}

    \item \textbf{Spectrum and Inverse Decomposition:} Both $H_{k+1}$ and $\widetilde{H}_{k+1}$ are symmetric positive definite (SPD), the spectrum of $H_{k+1}$ satisfies
    \begin{equation}
    \Lambda(H_{k+1}) = \Lambda(\widetilde{H}_{k+1}) \cup \{\gamma_{k+1}\},
    \end{equation}
    (where $\gamma_{k+1}$ has additional multiplicity $n - d_k$), and the inverse operator $B_{k+1} \triangleq H_{k+1}^{-1}$ decomposes as
    \begin{equation}
    B_{k+1} = U_k \widetilde{B}_{k+1} U_k^T + \gamma_{k+1}^{-1} U_k^\perp (U_k^\perp)^T, \qquad \widetilde{B}_{k+1} \triangleq \widetilde{H}_{k+1}^{-1}.
    \end{equation}
\end{enumerate}
\end{lemma}

\begin{proof}
Since the columns of $Q_k \triangleq \begin{bmatrix} U_k & U_k^\perp \end{bmatrix} \in \mathbb{R}^{n \times n}$ form a complete orthonormal basis of $\mathbb{R}^n$, $Q_k$ is an orthogonal matrix ($Q_k^T Q_k = Q_k Q_k^T = I_n$), which yields the four fundamental orthogonality identities

\begin{equation}
U_k^T U_k = I_{d_k}, 
\end{equation}

\begin{equation}
(U_k^\perp)^T U_k^\perp = I_{n - d_k}, 
\end{equation}

\begin{equation}
U_k^T U_k^\perp = 0_{d_k \times (n - d_k)}, 
\end{equation}

\begin{equation}
U_k U_k^T + U_k^\perp (U_k^\perp)^T = I_n.
\end{equation}

\noindent
Moreover, because $s_j, y_j \in \mathcal{S}_k = \operatorname{range}(U_k)$ for all $j = 1, \dots, \hat{m}$, every $s_j$ and $y_j$ is orthogonal to $\operatorname{range}(U_k^\perp)$ and invariant under orthogonal projection onto $\mathcal{S}_k$, i.e.,

\begin{equation}
(U_k^{\perp})s_j = 0,
\end{equation}

\begin{equation}
(U_k^{\perp})^T y_j = 0,
\end{equation}

\begin{equation}
U_k \tilde{s}_j = U_k U_k^T s_j = s_j,
\end{equation}

\begin{equation}
U_k \tilde{y}_j = U_k U_k^T y_j = y_j.
\end{equation}

\noindent
The identities together imply

\[
\|\tilde{s}_j\|_2^2 = \tilde{s}_j^T \tilde{s}_j = s_j^T U_k U_k^T s_j = s_j^T s_j = \|s_j\|_2^2,
\]
\[
\|\tilde{y}_j\|_2^2 = \tilde{y}_j^T \tilde{y}_j = y_j^T U_k U_k^T y_j = y_j^T y_j = \|y_j\|_2^2,
\]
\[
\tilde{y}_j^T \tilde{s}_j = y_j^T U_k U_k^T s_j = y_j^T s_j.
\]
Since every pair $(s_j, y_j)$ accepted into the memory buffer of Two-Sided L-BFGS satisfies $y_j^T s_j / \|s_j\|_2^2 \ge \epsilon > 0$ and $\|y_j\|_2^2 / (y_j^T s_j) \le M$, substituting the equalities above immediately yields $\tilde{y}_j^T \tilde{s}_j > 0$, $\tilde{y}_j^T \tilde{s}_j / \|\tilde{s}_j\|_2^2 \ge \epsilon$, and $\|\tilde{y}_j\|_2^2 / (\tilde{y}_j^T \tilde{s}_j) \le M$. \\
\\
We next prove the orthogonal block decomposition of $H_{k+1}$ by induction over  $j \in \{0, 1, \dots, \hat{m}\}$. For the base case, let $j=0$.  By construction, $H_{k+1}^{(0)} = \gamma_{k+1} I_n$ and $\widetilde{H}_{k+1}^{(0)} = \gamma_{k+1} I_{d_k}$. By identities, we have $H_{k+1}^{(0)} = \gamma_{k+1} \left( U_k U_k^T + U_k^\perp (U_k^\perp)^T \right) = U_k (\gamma_{k+1} I_{d_k}) U_k^T + \gamma_{k+1} U_k^\perp (U_k^\perp)^T = U_k \widetilde{H}_{k+1}^{(0)} U_k^T + \gamma_{k+1} U_k^\perp (U_k^\perp)^T$, so the base case holds. For the inductive hypothesis, suppose (2.23) holds for $j - 1$ ($1 \le j \le \hat{m}$), i.e.,
\[
H_{k+1}^{(j-1)} = U_k \widetilde{H}_{k+1}^{(j-1)} U_k^T + \gamma_{k+1} U_k^\perp (U_k^\perp)^T.
\]
Recall the $n \times n$ rank-two BFGS update for step $j$:
\begin{equation}\label{eq:full_bfgs}
H_{k+1}^{(j)} = \left(I_n - \rho_j s_j y_j^T\right) H_{k+1}^{(j-1)} \left(I_n - \rho_j y_j s_j^T\right) + \rho_j s_j s_j^T.
\end{equation}
To verify the block decomposition of $H_{k+1}^{(j)}$ in the orthonormal basis $Q_k = \begin{bmatrix} U_k & U_k^\perp \end{bmatrix}$, it suffices to compute the four blocks of $Q_k^T H_{k+1}^{(j)} Q_k$. \\
\\
First consider $(I_n - \rho_j y_j s_j^T)$ on $U_k$ and $U_k^\perp$. The orthogonal projections imply
\begin{align}
\left(I_n - \rho_j y_j s_j^T\right) U_k &= U_k - \rho_j (U_k \tilde{y}_j) \tilde{s}_j^T = U_k \left(I_{d_k} - \rho_j \tilde{y}_j \tilde{s}_j^T\right), \\
\left(I_n - \rho_j y_j s_j^T\right) U_k^\perp &= U_k^\perp - \rho_j y_j \left((U_k^\perp)^T s_j\right)^T = U_k^\perp.
\end{align}

\noindent
Taking transposes gives
\begin{equation}
U_k^T \left(I_n - \rho_j s_j y_j^T\right) = \left(I_{d_k} - \rho_j \tilde{s}_j \tilde{y}_j^T\right) U_k^T, \qquad (U_k^\perp)^T \left(I_n - \rho_j s_j y_j^T\right) = (U_k^\perp)^T.
\end{equation}

\noindent
For the top-left block $U_k^T H_{k+1}^{(j)} U_k$, pre-multiplying the BFGS recursion by $U_k^T$, post-multiplying by $U_k$, and applying the projection identities together with the inductive hypothesis yields
\begin{align*}
U_k^T H_{k+1}^{(j)} U_k 
&= \left(I_{d_k} - \rho_j \tilde{s}_j \tilde{y}_j^T\right) U_k^T \left[ U_k \widetilde{H}_{k+1}^{(j-1)} U_k^T + \gamma_{k+1} U_k^\perp (U_k^\perp)^T \right] U_k \left(I_{d_k} - \rho_j \tilde{y}_j \tilde{s}_j^T\right) \\
&\qquad + \rho_j (U_k^T s_j)(s_j^T U_k).
\end{align*}
Using $U_k^T U_k = I_{d_k}$, $U_k^T U_k^\perp = 0$, and $\tilde{s}_j = U_k^T s_j$, the cross term vanishes identically and this simplifies to
\[
U_k^T H_{k+1}^{(j)} U_k = \left(I_{d_k} - \rho_j \tilde{s}_j \tilde{y}_j^T\right) \widetilde{H}_{k+1}^{(j-1)} \left(I_{d_k} - \rho_j \tilde{y}_j \tilde{s}_j^T\right) + \rho_j \tilde{s}_j \tilde{s}_j^T = \widetilde{H}_{k+1}^{(j)}.
\]
For the top-right off-diagonal block $U_k^T H_{k+1}^{(j)} U_k^\perp$, substituting $(I_n - \rho_j y_j s_j^T)U_k^\perp = U_k^\perp$ and $(U_k^\perp)^T s_j = 0$ gives
\begin{align*}
U_k^T H_{k+1}^{(j)} U_k^\perp 
&= \left(I_{d_k} - \rho_j \tilde{s}_j \tilde{y}_j^T\right) \left[ \widetilde{H}_{k+1}^{(j-1)} \big(U_k^T U_k^\perp\big) + \gamma_{k+1} \big(U_k^T U_k^\perp\big) \right] = 0_{d_k \times (n - d_k)},
\end{align*}
since $U_k^T U_k^\perp = 0$. By symmetry of $H_{k+1}^{(j)}$, the bottom-left block also vanishes:
\[
(U_k^\perp)^T H_{k+1}^{(j)} U_k = \left(U_k^T H_{k+1}^{(j)} U_k^\perp\right)^T = 0_{(n - d_k) \times d_k}.
\]
For the bottom-right block $(U_k^\perp)^T H_{k+1}^{(j)} U_k^\perp$, using $(I_n - \rho_j y_j s_j^T)U_k^\perp = U_k^\perp$ and \\ $(U_k^\perp)^T s_j = 0$ yields
\begin{align*}
(U_k^\perp)^T H_{k+1}^{(j)} U_k^\perp 
&= \gamma_{k+1} \left((U_k^\perp)^T U_k^\perp\right)^2 = \gamma_{k+1} I_{n - d_k}.
\end{align*}

\noindent
Combining the four blocks shows that $Q_k^T H_{k+1}^{(j)} Q_k = \operatorname{diag}\!\big(\widetilde{H}_{k+1}^{(j)}, \, \gamma_{k+1} I_{n - d_k}\big)$. Since $Q_k$ is orthogonal ($Q_k Q_k^T = I_n$), multiplying on the left by $Q_k$ and on the right by $Q_k^T$ yields
\[
H_{k+1}^{(j)} = Q_k \begin{bmatrix} \widetilde{H}_{k+1}^{(j)} & 0 \\ 0 & \gamma_{k+1} I_{n - d_k} \end{bmatrix} Q_k^T = U_k \widetilde{H}_{k+1}^{(j)} U_k^T + \gamma_{k+1} U_k^\perp (U_k^\perp)^T,
\]
which completes the induction. Setting $j = \hat{m}$ gives \\ $H_{k+1} = U_k \widetilde{H}_{k+1} U_k^T + \gamma_{k+1} U_k^\perp (U_k^\perp)^T$. \\
\\
We last prove spectrum and inverse decomposition. Orthogonal similarity preserves the spectrum and algebraic multiplicities of symmetric matrices, so we have
\[
\Lambda(H_{k+1}) = \Lambda\!\left(Q_k^T H_{k+1} Q_k\right) = \Lambda(\widetilde{H}_{k+1}) \cup \{\gamma_{k+1}\},
\]
with $\gamma_{k+1}$ having additional multiplicity $n - d_k$. Because $\widetilde{H}_{k+1}^{(0)} = \gamma_{k+1} I_{d_k} \succ 0$ (as $\gamma_{k+1} \ge 1/M > 0$) and each rank-two BFGS update preserves symmetry and positive definiteness whenever $\tilde{y}_j^T \tilde{s}_j > 0$, $\widetilde{H}_{k+1}$ is symmetric positive definite (SPD) and invertible with $\widetilde{B}_{k+1} \triangleq \widetilde{H}_{k+1}^{-1} \succ 0$. Direct multiplication using the orthogonality identities confirms
\begin{align*}
&\left(U_k \widetilde{H}_{k+1} U_k^T + \gamma_{k+1} U_k^\perp (U_k^\perp)^T\right) \left(U_k \widetilde{B}_{k+1} U_k^T + \gamma_{k+1}^{-1} U_k^\perp (U_k^\perp)^T\right) \\
&\qquad = U_k \big(\widetilde{H}_{k+1} \widetilde{B}_{k+1}\big) U_k^T + \big(\gamma_{k+1}\gamma_{k+1}^{-1}\big) U_k^\perp (U_k^\perp)^T = U_k U_k^T + U_k^\perp (U_k^\perp)^T = I_n,
\end{align*}

\noindent
so $B_{k+1} = H_{k+1}^{-1} = U_k \widetilde{B}_{k+1} U_k^T + \gamma_{k+1}^{-1} U_k^\perp (U_k^\perp)^T$.
\end{proof}

\noindent
This subspace decomposition result lends itself to a dimension-independent condition number bound of $H_{k+1}$ more palatable than the worst-case bound derived earlier.

\begin{theorem}[Dimension-Independent Upper Bound on $\kappa_{\max}(H_{k+1})$]
Let \\ $\{H_{k+1}\}_{k=0}^\infty$ be the sequence of inverse Hessian approximation updates generated by Two-Sided L-BFGS with memory depth $m \ge 1$ and envelope parameters $0 < \epsilon \le M$. Define the dimension-independent constant
\begin{equation}
C^*(m, \epsilon, M) \triangleq 2m \max\left\{\frac{1}{M} + \ln M, \, \frac{1}{\epsilon} + \ln \epsilon\right\} + \frac{m}{\epsilon} + m \ln\left(\frac{3m M}{\epsilon}\right),
\end{equation}
and let $0 < m_1 \le 1 \le M_1$ be the two positive roots of the scalar transcendental equation

\begin{equation}
\lambda - \ln \lambda = C^*(m, \epsilon, M) - 2m + 1.
\end{equation}

\noindent
Then $\forall n \ge 1$ and $\forall k \ge 0$, all eigenvalues of $H_{k+1}$ satisfy $m_1 \le \lambda \le M_1$, and the Euclidean condition number satisfies
\begin{equation}
\kappa_2(H_{k+1}) \le \kappa_{\max}(m, \epsilon, M) \triangleq \frac{M_1}{m_1} < \infty,
\end{equation}

\noindent
where $\kappa_{\max}(m, \epsilon, M)$ depends solely on $(m, \epsilon, M)$ and is thus completely independent of $n$.
\end{theorem}

\begin{proof}
Note that, $\forall x > 0$, the scalar function $h(x) \triangleq x - \ln x$ satisfies $h'(x) = 1 - \frac{1}{x}$ and $h''(x) = \frac{1}{x^2} > 0$, so $h(x) \ge h(1) = 1$ with equality iff $x = 1$. Since $M \ge \epsilon > 0$, $m \ge 1$, and $\frac{3mM}{\epsilon} \ge 3 > 1$, we have
\[
a = \max\left\{h\!\left(\tfrac{1}{M}\right), \, h\!\left(\tfrac{1}{\epsilon}\right)\right\} \ge 1, \qquad C^*(m, \epsilon, M) > 2m,
\]
so we have
\begin{equation}\label{eq:R_gt_1}
R \triangleq C^*(m, \epsilon, M) - 2m + 1 > 1.
\end{equation}

\noindent
$h(\lambda) = \lambda - \ln \lambda$ is continuous and strictly decreasing from $+\infty$ to $1$ on $(0, 1]$, and continuous and strictly increasing from $1$ to $+\infty$ on $[1, \infty)$, so the Intermediate Value Theorem guarantees that $R>1$ admits exactly two positive roots $0 < m_1 < 1 < M_1$, and that 
\begin{equation}
\lambda > 0 \quad \text{and} \quad \lambda - \ln \lambda \le R \iff m_1 \le \lambda \le M_1.
\end{equation}

\noindent
Fix any ambient dimension $n \geq 1$ and iteration $k \geq 0$. Let $\hat{m} \in \{0, 1, \dots, m\}$ be the number of secant pairs currently stored in the rolling memory buffer, let $\mathcal{S}_k \triangleq \operatorname{span}\{s_1, \dots, s_{\hat{m}}, y_1, \dots, y_{\hat{m}}\} \subseteq \mathbb{R}^n$, and let $d_k \triangleq \dim(\mathcal{S}_k)$. Since $\mathcal{S}_k$ is spanned by $2\hat{m} \le 2m$ vectors in $\mathbb{R}^n$, its dimension satisfies

\begin{equation}
0 \le d_k \le \min(n, 2\hat{m}) \le 2m.
\end{equation}

\noindent
We verify that every $\lambda \in \Lambda(H_{k+1})$ satisfies $\lambda - \ln \lambda \le R$ by analyzing the cases $d_k = 0$ and $1 \le d_k \le 2m$. Consider the first case where $d_k = 0$. This occurs iff $\hat{m} = 0$ (i.e., no secant pairs are stored in the memory buffer), in which case $H_{k+1} = \gamma_{k+1} I_n$ with $\gamma_{k+1} \in [1/M, 1/\epsilon]$. Because $h(x) = x - \ln x$ is convex on $(0, \infty)$, its maximum on the closed interval $[1/M, 1/\epsilon]$ is attained at an endpoint, i.e., 

\begin{equation}
\gamma_{k+1} - \ln \gamma_{k+1} \le \max\left\{h\!\left(\tfrac{1}{M}\right), \, h\!\left(\tfrac{1}{\epsilon}\right)\right\} = a.
\end{equation}

\noindent
Since $a \ge 1$, $m \ge 1$, and $\frac{m}{\epsilon} + m\ln\left(\frac{3mM}{\epsilon}\right) > 0$, we have
\[
a \le 2m a - 2m + 1 < C^*(m, \epsilon, M) - 2m + 1 = R.
\]
Thus $\gamma_{k+1} - \ln \gamma_{k+1} < R$, so the unique eigenvalue $\lambda = \gamma_{k+1}$ satisfies $m_1 < \gamma_{k+1} < M_1$ and $\kappa_2(H_{k+1}) = 1 < \kappa_{\max}(m, \epsilon, M)$. \\
\\
We next consider the other case where $1 \leq d_k \leq 2m$. Let $\widetilde{H}_{k+1} \in \mathbb{R}^{d_k \times d_k}$ be the reduced inverse Hessian operator on $\mathcal{S}_k$ defined in Lemma 2.4 (with $\widetilde{H}_{k+1} \triangleq H_{k+1}$ if $d_k = n$). By Lemma 2.4, $\widetilde{H}_{k+1} \succ 0$ and
\begin{equation}
\Lambda(H_{k+1}) = \Lambda(\widetilde{H}_{k+1}) \cup \{\gamma_{k+1}\},
\end{equation}
\noindent
where $\{\gamma_{k+1}\}$ is omitted if $d_k = n$. $\gamma_{k+1} - \ln \gamma_{k+1} < R$, so it only remains to bound the eigenvalues of $\widetilde{H}_{k+1}$, which we can again achieve via a trace-determinant argument per \cite{BN89}. Applying the trace-determinant potential recursion on $\mathbb{R}^{d_k}$ to the sequence $\{\widetilde{H}_{k+1}^{(j)}\}_{j=0}^{\hat{m}}$ gives
\begin{equation}
\psi\!\left(\widetilde{H}_{k+1}\right) = \operatorname{tr}\!\left(\widetilde{H}_{k+1}\right) - \ln\det\!\left(\widetilde{H}_{k+1}\right) \le C_{d_k}^*(m, \epsilon, M),
\end{equation}
where, for any real $\delta > 0$,
\[
C_\delta^*(m, \epsilon, M) \triangleq \delta a + \frac{m}{\epsilon} + m\ln\!\left(\frac{(\delta + m)M}{\epsilon}\right).
\]
Let $0 < \tilde{\lambda}_1 \le \tilde{\lambda}_2 \le \dots \le \tilde{\lambda}_{d_k}$ denote the eigenvalues of $\widetilde{H}_{k+1} \succ 0$. Expanding the trace and log-determinant gives
\[
\sum_{i=1}^{d_k} \big(\tilde{\lambda}_i - \ln \tilde{\lambda}_i\big) \le C_{d_k}^*(m, \epsilon, M).
\]
Fix any index $i^* \in \{1, \dots, d_k\}$. Using the elementary inequality $x - \ln x \ge 1$ for all $x > 0$ on the remaining $d_k - 1$ eigenvalues yields
\[
\big(\tilde{\lambda}_{i^*} - \ln \tilde{\lambda}_{i^*}\big) + (d_k - 1) \le \sum_{i=1}^{d_k} \big(\tilde{\lambda}_i - \ln \tilde{\lambda}_i\big) \le C_{d_k}^*(m, \epsilon, M),
\]
and hence
\begin{equation}
\tilde{\lambda}_{i^*} - \ln \tilde{\lambda}_{i^*} \le g(d_k), \qquad g(\delta) \triangleq C_\delta^*(m, \epsilon, M) - \delta + 1.
\end{equation}
Differentiating $g(\delta)$ for $\delta > 0$ gives
\[
g'(\delta) = (a - 1) + \frac{m}{\delta + m} > 0,
\]
since $a \ge 1$ and $m \ge 1$. Consequently, $g(\delta)$ is strictly increasing on $(0, \infty)$. Applying the unconditional dimension bound $d_k$ yields
\[
\tilde{\lambda}_{i^*} - \ln \tilde{\lambda}_{i^*} \le g(d_k) \le g(2m) = C_{2m}^*(m, \epsilon, M) - 2m + 1 = C^*(m, \epsilon, M) - 2m + 1 = R.
\]
Since $i^* \in \{1, \dots, d_k\}$ was arbitrary and $\gamma_{k+1} - \ln \gamma_{k+1} < R$, every eigenvalue $\lambda \in \Lambda(H_{k+1})$ satisfies $m_1 \le \lambda \le M_1$. Therefore,
\[
\kappa_2(H_{k+1}) = \frac{\lambda_{\max}(H_{k+1})}{\lambda_{\min}(H_{k+1})} \le \frac{M_1}{m_1} = \kappa_{\max}(m, \epsilon, M) < \infty.
\]
\end{proof}

\begin{corollary}[Explicit Elementary Upper Bound on $\kappa_{\max}$]
Under the assumptions of Theorem 2.5, define
\[
R \triangleq 2m\left(\max\left\{\frac{1}{M} + \ln M, \, \frac{1}{\epsilon} + \ln \epsilon\right\} - 1\right) + \frac{m}{\epsilon} + m \ln\!\left(\frac{3m M}{\epsilon}\right) + 1 > 1.
\]
Then, $\forall n \geq 1$ and $\forall k \geq 0$, the eigenvalues of $H_{k+1}$ satisfy $e^{-R} < m_1 \le \lambda \le M_1 < 2R$, and the condition number admits the explicit, dimension-independent elementary bound \\ $\kappa_2(H_{k+1}) < 2R \, e^{R} = 2R \left(\frac{3mM}{\epsilon}\right)^{\!m} \exp\!\left(2m\left(\max\left\{\frac{1}{M} + \ln M, \, \frac{1}{\epsilon} + \ln \epsilon\right\} - 1\right) + \frac{m}{\epsilon} + 1\right)$.
\end{corollary}

\begin{proof}
Since $0 < m_1 < 1$, we have $\ln m_1 = m_1 - R > -R$, so $m_1 > e^{-R}$. For the upper root $M_1 > 1$, the elementary inequality $\ln x \le x/2$ (valid for all $x > 0$ since $x \mapsto \ln x - x/2$ attains its global maximum $\ln 2 - 1 < 0$ at $x = 2$) implies
\[
R = M_1 - \ln M_1 > M_1 - \frac{M_1}{2} = \frac{M_1}{2},
\]
and hence $M_1 < 2R$. Dividing the upper bound on $M_1$ by the lower bound on $m_1$ gives $\kappa_{\max}(m, \epsilon, M) = M_1 / m_1 < 2R \, e^R$. Substituting the definition of $R$ yields the expanded expression.
\end{proof}

\noindent
We can now perform asymptotic scaling analysis with respect to each of $m$, $\epsilon$, and $M$, respectively. We have already derived $\kappa_{\max} < 2Re^R$, so we find the lower bound of $\kappa_{\max}$. Because $M_1 > 1$, its natural logarithm is strictly positive, so we have
\[
M_1 = R + \text{ln}(R) > R.
\]
Since $m_1 - \ln m_1 = R$ for $m_1 \in (0, 1)$, we equivalently have $m_1 = e^{m_1}e^{-R}$. Because $0 < m_1 < 1$ and the exponential function is strictly increasing, we have $1 < e^{m_1} < e^1 = e$. Multiplying through by $e^{-R} > 0$ yields
\[
m_1 < (e)e^{-R}.
\]
Then we obtain the lower bound
\[
\kappa_{\max}(m, \epsilon, M) = \frac{M_1}{m_1} > \frac{R}{e} \, e^R.
\]
Hence,
\[
\frac{R}{e}e^R < \kappa_{\max}(m,\epsilon,M) < 2Re^R,
\]
which implies that $\kappa_{\max}(m, \epsilon, M) = O(Re^R)$. \\
\\
This asymptotic scaling analysis for ambient dimension-independent $\kappa_{\max}$ yields insight with respect to the qualitative behavior of each of the hyperparameters $m$, $\epsilon$, and $M$, respectively. Consider the upper curvature ceiling, i.e., $M \rightarrow \infty$ for fixed $m, \epsilon$. As $M \rightarrow \infty$ with fixed $\epsilon > 0$, $\frac{1}{M} + \text{ln}(M) \sim \text{ln}(M) \rightarrow \infty$, while $\frac{1}{\epsilon} + \text{ln}(\epsilon) = O(1)$, so the maximum is attained at $\frac{1}{M} + \ln M$. Hence, $R = 3m \ln M + O(1) = O(\ln M)$. Moreover, $e^R = O(M^{3m})[O(1)][O(1)] = O(M^{3m})$. This implies
\[
\kappa_{\max}(m, \epsilon, M \rightarrow \infty) = O\!\left(M^{3m} \ln M\right)
\]
for $M \rightarrow \infty$. In practice, this entails that setting a large value of upper safeguard $M$ carries a mild, polynomial penalty in worst-case conditioning (for fixed $m$). \\
\\
We next consider $\epsilon \rightarrow 0^+$ with fixed $m, M$. For small $\epsilon > 0$, $\max\{\frac{1}{M} + \ln(M), \frac{1}{\epsilon} + \ln(\epsilon)\} = \frac{1}{\epsilon} + \ln(\epsilon)$. This implies
\[
R = \frac{3m}{\epsilon} + m\ln(\epsilon) + B(m,M)
\]
for $B(m,M) \triangleq m(\ln(3mM)-2)+1 = O(1)$. Thus, we have
\[
R = \frac{3m}{\epsilon} + m\ln(\epsilon) + O(1).
\]
Thus, $R = O(\frac{1}{\epsilon})$. Moreover,
\[
e^R = \text{exp}(\frac{3m}{\epsilon} + m\ln(\epsilon) + B(m,M)) = O(e^me^{\frac{3m}{\epsilon}}).
\]
Thus,
\[
\kappa_{\max}(m,e\rightarrow0^+, M) = O(\frac{1}{\epsilon})O(e^me^{\frac{3m}{\epsilon}}) = O(e^{m-1}e^{\frac{3m}{\epsilon}}).
\]
Loosening the lower curvature safeguard $\epsilon \to 0^+$ degrades worst-case conditioning exponentially faster than loosening $M \to \infty$. This theoretically explains why standard L-BFGS without the Li-Fukushima cautious update rule is vulnerable to severe ill-conditioning near flat regions or near nullspaces. \\
\\
We last consider $m \rightarrow \infty$ with fixed $\epsilon, M$. Note that, in practice, typically $m \in [3,20]$ for L-BFGS \cite{NW06}. Let $a \triangleq \max\{M^{-1} + \ln M, \, \epsilon^{-1} + \ln \epsilon\}$, which gives $R = m\ln m + c(\epsilon, M) m + 1 = O(m\ln m)$, where $c(\epsilon, M) \triangleq 2(a - 1) + \frac{1}{\epsilon} + \ln\!\left(\frac{3M}{\epsilon}\right)$. Since $\kappa_{\max} < 2Re^R$, we have
\[
\kappa_{\max}(m\rightarrow \infty, \epsilon, M) = O\!\left(m^{m+1} (\ln m) \, e^{c(\epsilon, M) m}\right).
\]
This bound provides additional justification for the typical choice for practitioners to set relatively small $m \in [3,20]$ \cite{NW06}, since doing so keeps $\kappa_{\max}$ a moderate, $n$-independent constant, while excessively large $m$ worsens the worst-case bound super-exponentially. \\
\\
We summarize our asymptotic scaling results as follows:

\begin{table}[htbp]
\centering
\small
\setlength{\tabcolsep}{4pt}
\caption{Asymptotic scaling of $R(m, \epsilon, M)$ and the unconditional worst-case condition number bound $\kappa_{\max}(m, \epsilon, M) = M_1 / m_1$ across hyperparameter regimes, where $a \triangleq \max\{M^{-1} + \ln M, \, \epsilon^{-1} + \ln \epsilon\} > 1$ and $c(\epsilon, M) \triangleq 2(a - 1) + \epsilon^{-1} + \ln(3M/\epsilon)$.}
\renewcommand{\arraystretch}{1.15}
\begin{tabular}{@{}llll@{}}
\toprule
\textbf{\makecell[l]{Hyperparameter\\Regime}} & \textbf{\makecell[l]{Scaling\\of $R$}} & \textbf{\makecell[l]{Asymptotic Scaling\\of $\kappa_{\max}$}} & \textbf{\makecell[l]{Qualitative\\Behavior}} \\
\midrule
$n \to \infty$ (fixed $m, \epsilon, M$) & $O(1)$ & $O(1)$ & Dimension-independent \\
$M \to \infty$ (fixed $m, \epsilon$) & $O(\ln M)$ & $O\!\left(M^{3m} \ln M\right)$ & Polynomial in $M$ \\
$\epsilon \to 0^+$ (fixed $m, M$) & $O(\epsilon^{-1})$ & $O\!\left(\epsilon^{m-1} e^{3m/\epsilon}\right)$ & Exponential in $1/\epsilon$ \\
$m \to \infty$ (fixed $\epsilon, M$) & $O(m \ln m)$ & $O\!\left(m^{m+1} (\ln m) \, e^{c(\epsilon, M) m}\right)$ & Super-exponential in $m$ \\
\bottomrule
\end{tabular}
\end{table}

\section{Refined Convergence Analysis \& Eventual Envelope Acceptance Guarantee}

\cite{Li26} proved that Two-Sided L-BFGS, under standard assumptions, satisfies global convergence to a first-order stationary point, i.e.,

\begin{equation}
\lim_{k \rightarrow \infty} \|\nabla f(x_k)\| = 0,
\end{equation}

\noindent
but did yield any explicit convergence rates beyond this. We provide such explicit convergence rates under smooth non-convex, strongly-convex, and Polyak-\L ojasiewicz (PL) condition \cite{KNS16} regimes, as well as an eventual envelope-acceptance guarantee near nondegenerate local minimizers, i.e., proving that update skipping ceases asymptotically.

\subsection{Requisite Theoretical Assumptions}

Throughout this section, we impose the following standard regularity and line-search assumptions. The objective function $f : \mathbb{R}^n \to \mathbb{R}$ is twice continuously differentiable on an open neighborhood of the initial sublevel set
\[
\Omega \triangleq \{x \in \mathbb{R}^n : f(x) \le f(x_0)\}.
\]
The sublevel set $\Omega$ is compact (and hence $f$ is bounded below on $\Omega$ by $f_{\inf} \triangleq \min_{x \in \Omega} f(x) > -\infty$), and $\nabla f$ is $\beta$-Lipschitz continuous on $\Omega$, i.e., 
\begin{equation}
\|\nabla f(x) - \nabla f(y)\|_2 \le \beta \|x - y\|_2 \qquad \forall x, y \in \Omega.
\end{equation}
Moreover, at every iteration $k \ge 0$ with $\nabla f(x_k) \neq 0$, the step size $\alpha_k > 0$ satisfies the strong Wolfe conditions \cite{NW06} with constants $0 < c_1 < c_2 < 1$\footnote{The first inequality is known as the \textit{Armijo condition} \cite{NW06}}:
\begin{align}
f(x_k + \alpha_k p_k) &\le f(x_k) + c_1 \alpha_k \nabla f(x_k)^T p_k, \label{eq:wolfe_armijo} \\
|\nabla f(x_k + \alpha_k p_k)^T p_k| &\le c_2 |\nabla f(x_k)^T p_k|,
\end{align}
where $p_k = -H_k \nabla f(x_k)$ with $H_0 = \gamma_0 I_n$ ($\gamma_0 \in [1/M, 1/\epsilon]$) and $H_k$ generated by Two-Sided L-BFGS for $k \ge 1$. We begin by deriving a uniform descent inequality for Two-Sided L-BFGS, along with showing that the method has other desirable descent characteristics.

\begin{lemma}[Uniform Descent and Angle Bounds]
Suppose the aforementioned assumptions hold, and let $0 < m_1 < 1 < M_1$ and $\kappa_{\max} \triangleq \kappa_{\max}(m, \epsilon, M) = \frac{M_1}{m_1}$ be the ambient dimension-independent spectral bound. Define the angle $\theta_k \in [0, \pi/2)$ between the steepest descent direction $-\nabla f(x_k)$ and the search direction $p_k = -H_k \nabla f(x_k)$ via
\begin{equation}
\cos\theta_k \triangleq \frac{-\nabla f(x_k)^T p_k}{\|\nabla f(x_k)\|_2 \|p_k\|_2} = \frac{\nabla f(x_k)^T H_k \nabla f(x_k)}{\|\nabla f(x_k)\|_2 \|H_k \nabla f(x_k)\|_2}
\end{equation}
whenever $\nabla f(x_k) \neq 0$. Then for every iteration $k \ge 0$ with $\nabla f(x_k) \neq 0$:
\begin{enumerate}
    \item $x_k \in \Omega$, $p_k$ is a strict descent direction, and $\cos \theta_k \ge \kappa_{\max}^{-1} > 0$.
    \item The single-step objective decrease satisfies
    \begin{equation}\label{eq:single_step_decrease}
    f(x_k) - f(x_{k+1}) \ge \frac{c_1(1 - c_2)}{\beta \, \kappa_{\max}^2} \|\nabla f(x_k)\|_2^2.
    \end{equation}
\end{enumerate}
\end{lemma}

\begin{proof}
We prove $x_k \in \Omega$ for all $k$ by induction. Recall the sublevel set given as
\[
\Omega \triangleq \{x \in \mathbb{R}^n : f(x) \le f(x_0)\}.
\]
For the base case, let $k=0$. Then clearly $x_0 \in \Omega$ since $f(x_0) \leq f(x_0)$ holds trivially, so $x_0 \in \Omega$ by definition. For the inductive hypothesis, suppose that $x_k \in \Omega$ for $k \geq 0$, i.e., $f(x_k) \leq f(x_0)$. We want to show that $f(x_{k+1}) \leq f(x_0)$. We consider the state of the algorithm at iteration $k+1$, whereby it terminates if $\nabla f(x_k) = 0$ and continues performing updates otherwise. If $\nabla f(x_k) = 0$, then $f(x_{k+1}) = f(x_k)$, which implies $f(x_{k+1}) = f(x_k) \leq f(x_0)$. Now suppose $\nabla f(x_k) \neq 0$. By Theorem 2.5, since $\forall n \ge 1$ and $\forall k \ge 0$, all eigenvalues of $H_{k+1}$ satisfy $m_1 \le \lambda \le M_1$, it follows that $H_k \succ 0$ with $m_1 I_n \preceq H_k \preceq M_1 I_n$. Therefore, the search direction $p_k = -H_k \nabla f(x_k)$ is a strict descent direction with
\[
\nabla f(x_k)^T p_k = -\nabla f(x_k)^T H_k \nabla f(x_k) \le -m_1 \Vert{}\nabla f(x_k)\Vert{}_2^2 < 0.
\]
Since the step size satisfies $\alpha_k > 0$ and the Armijo constant satisfies $c_1 > 0$, the sufficient decrease condition gives
\[
f(x_{k+1}) = f(x_k + \alpha_k p_k) \le f(x_k) + c_1 \alpha_k \nabla f(x_k)^T p_k < f(x_k).
\]
With our inductive hypothesis $f(x_k) \le f(x_0)$, we thus have
\[
f(x_{k+1}) < f(x_k) \leq f(x_0),
\]
which implies that $x_{k+1} \in \Omega$. Therefore, $\forall k$, $x_k \in \Omega$ by induction. \\
\\
We next show that $p_k$ is a strict descent direction by cases. Recall $p_k = -H_k \nabla f(x_k)$ with $H_k \succ 0$ where $m_1 I_n \preceq H_k \preceq M_1 I_n$, and consider any iteration $k \ge 0$ with $\|\nabla f(x_k)\|_2 > 0$. Setting $g_k \triangleq \nabla f(x_k)$, the directional derivative along $p_k$ satisfies
\[
g_k^T p_k = -g_k^T H_k g_k.
\]
By initialization, $H_0 = \gamma_0 I_n$ with $\gamma_0 \in [1/M, 1/\epsilon]$. $\gamma_0 - \ln \gamma_0 \le a < R$, so $m_1 < \gamma_0 < M_1$, and we have
\[
g_0^T p_0 = -\gamma_0 \|g_0\|_2^2 \le -m_1 \|g_0\|_2^2 < 0.
\]
Therefore, $p_0$ is a strict descent direction at $k=0$. Next consider $k \geq 1$. $H_k$ is symmetric positive definite (SPD) and $m_1 I_n \preceq H_k \preceq M_1 I_n$. By the Rayleigh quotient characterization of the minimum eigenvalue,
\[
g_k^T H_k g_k \ge \lambda_{\min}(H_k) \|g_k\|_2^2 \ge m_1 \|g_k\|_2^2 > 0,
\]
since $m_1 > 0$ and $\|g_k\|_2 > 0$. Negating both sides yields
\[
g_k^T p_k = -g_k^T H_k g_k \le -m_1 \|g_k\|_2^2 < 0,
\]
so $p_k$ is a strict descent direction for all $k \geq 0$. Furthermore, since $\|H_k \nabla f(x_k)\|_2 \le M_1 \|\nabla f(x_k)\|_2$, it follows that
\[
\cos\theta_k = \frac{\nabla f(x_k)^T H_k \nabla f(x_k)}{\|\nabla f(x_k)\|_2 \|H_k \nabla f(x_k)\|_2} \ge \frac{m_1 \|\nabla f(x_k)\|_2^2}{M_1 \|\nabla f(x_k)\|_2^2} = \frac{m_1}{M_1} = \kappa_{\max}^{-1} > 0.
\]
Since $p_k$ is a strict descent direction and $f$ is bounded below on $\Omega$, the strong Wolfe line search terminates with a step size $\alpha_k > 0$ satisfying
\begin{align}
f(x_k + \alpha_k p_k) &\le f(x_k) + c_1 \alpha_k \nabla f(x_k)^T p_k,  \\
|\nabla f(x_k + \alpha_k p_k)^T p_k| &\le c_2 |\nabla f(x_k)^T p_k|. 
\end{align}

\noindent
Because $c_1 \alpha_k \nabla f(x_k)^T p_k < 0$, the Armijo condition immediately gives $f(x_{k+1}) < f(x_k) \le f(x_0)$, so $x_{k+1} \in \Omega$. Moreover, using the $\beta$-Lipschitz continuity of $\nabla f$ on $\Omega$ together with the upper curvature bound from the strong Wolfe conditions, $\nabla f(x_{k+1})^T p_k \ge c_2 \nabla f(x_k)^T p_k$, and we obtain

\begin{multline}
(c_2 - 1)\nabla f(x_k)^T p_k \le (\nabla f(x_{k+1}) - \nabla f(x_k))^T p_k \le \|\nabla f(x_{k+1}) - \nabla f(x_k)\|_2 \|p_k\|_2 \le \\ \beta \alpha_k \|p_k\|_2^2.  
\end{multline}

\noindent
Rearranging for $\alpha_k$ yields the lower bound
\[
\alpha_k \ge \frac{1 - c_2}{\beta} \frac{-\nabla f(x_k)^T p_k}{\|p_k\|_2^2}.
\]
Substituting this inequality into the Armijo condition gives

\begin{multline}
f(x_k) - f(x_{k+1}) \ge -c_1 \alpha_k \nabla f(x_k)^T p_k \ge \frac{c_1(1 - c_2)}{\beta} \left(\frac{-\nabla f(x_k)^T p_k}{\|p_k\|_2}\right)^2 = \\ \frac{c_1(1 - c_2)}{\beta} \cos^2\theta_k \|\nabla f(x_k)\|_2^2.
\end{multline}
\end{proof}

\subsection{Non-Asymptotic Global Ergodic Complexity}

Summing the uniform descent inequality across iterations yields a global complexity rate that matches first-order SGD in its $O(1/\sqrt{T})$ iteration dependence \cite{GL13} while keeping all problem-independent constants strictly free of the ambient dimension $n$.

\begin{theorem}[Global Convergence and Explicit Rate on Smooth Nonconvex Objectives]
Suppose the uniform descent lemma holds, and let $f_{\inf} \triangleq \inf_{x \in \Omega} f(x) > -\infty$ where $\nabla f$ is $\beta$-Lipschitz continuous on $\Omega$. Then for every $T \ge 1$, the iterates $\{x_k\}_{k=0}^{T}$ generated by Two-Sided L-BFGS satisfy
\begin{equation}\label{eq:nonconvex_rate}
\min_{0 \le k \le T} \|\nabla f(x_k)\|_2^2 \le \frac{\beta \, \kappa_{\max}^2 \bigl(f(x_0) - f_{\inf}\bigr)}{c_1(1 - c_2)(T + 1)} \le \frac{\beta \, \kappa_{\max}^2 \bigl(f(x_0) - f_{\inf}\bigr)}{c_1(1 - c_2) T},
\end{equation}
and consequently $\lim_{k \to \infty} \|\nabla f(x_k)\|_2 = 0$. In particular, for every $\varepsilon > 0$, Two-Sided L-BFGS reaches an $\varepsilon$-stationary point satisfying $\|\nabla f(x_k)\|_2 \le \varepsilon$ within at most
\begin{equation}\label{eq:nonconvex_complexity}
T \le \left\lceil \frac{\beta \, \kappa_{\max}^2 \bigl(f(x_0) - f_{\inf}\bigr)}{c_1(1 - c_2) \varepsilon^2} \right\rceil
\end{equation}
iterations, where the algorithmic conditioning factor $\kappa_{\max} = \kappa_{\max}(m, \epsilon, M)$ is independent of the ambient dimension $n$.
\end{theorem}

\begin{proof}
Fix any integer $T \ge 1$. We prove \eqref{eq:nonconvex_rate} by considering two cases. First, if there exists some $k \in \{0, \dots, T\}$ such that $\|\nabla f(x_k)\|_2^2 = 0$, then \\ $\min_{0 \le k \le T} \|\nabla f(x_k)\|_2^2 = 0$ and \eqref{eq:nonconvex_rate} holds trivially since $f(x_0) \ge f_{\inf}$ and $c_1(1 - c_2) > 0$. Second, suppose $\|\nabla f(x_k)\|_2^2 \neq 0$ for all $0 \le k \le T$. Summing the single-step decrease inequality \eqref{eq:single_step_decrease} from $k = 0$ to $T$ and telescoping the objective values yields
\[
\frac{c_1(1 - c_2)}{\beta \, \kappa_{\max}^2} \sum_{k=0}^{T} \|\nabla f(x_k)\|_2^2 \le \sum_{k=0}^{T} \bigl(f(x_k) - f(x_{k+1})\bigr) = f(x_0) - f(x_{T+1}) \le f(x_0) - f_{\inf},
\]
where the final inequality follows from $x_{T+1} \in \Omega$ and the definition of $f_{\inf}$. Lower-bounding the left-hand sum by $(T + 1) \min_{0 \le k \le T} \|\nabla f(x_k)\|_2^2$ and rearranging gives
\begin{equation*}
\min_{0 \le k \le T} \|\nabla f(x_k)\|_2^2 \le \frac{\beta \, \kappa_{\max}^2 \bigl(f(x_0) - f_{\inf}\bigr)}{c_1(1 - c_2)(T + 1)} \le \frac{\beta \, \kappa_{\max}^2 \bigl(f(x_0) - f_{\inf}\bigr)}{c_1(1 - c_2) T} = O\!\left(\frac{1}{T}\right),
\end{equation*}
or equivalently,
\begin{equation*}
\min_{0 \le k \le T} \|\nabla f(x_k)\|_2 \le \kappa_{\max} \sqrt{\frac{\beta \bigl(f(x_0) - f_{\inf}\bigr)}{c_1(1 - c_2) T}} = O\!\left(\frac{1}{\sqrt{T}}\right).
\end{equation*}

\noindent
Moreover, whether the algorithm terminates finitely (in which case $\nabla f(x_k) = 0$ for all sufficiently large $k$) or generates an infinite sequence of non-stationary iterates, letting $T \to \infty$ in the partial-sum bound shows that
\[
\sum_{k=0}^\infty \|\nabla f(x_k)\|_2^2 \le \frac{\beta \, \kappa_{\max}^2 \bigl(f(x_0) - f_{\inf}\bigr)}{c_1(1 - c_2)} < \infty,
\]
which implies $\lim_{k \to \infty} \|\nabla f(x_k)\|_2 = 0$. Finally, for every $\varepsilon > 0$, choosing $T$ to be the right-hand side of \eqref{eq:nonconvex_complexity} ensures that the right-hand side of \eqref{eq:nonconvex_rate} is at most $\varepsilon^2$; taking square roots yields $\min_{0 \le k \le T} \|\nabla f(x_k)\|_2 \le \varepsilon$. Thus, Two-Sided L-BFGS reaching $\Vert{}\nabla f(x_k)\Vert{}_2 \le \varepsilon$ in this regime takes at most $O(1/\varepsilon^2)$ iterations.
\end{proof}

\noindent
We also consider complexity analysis of Two-Sided L-BFGS in the context of $\mu$-strongly-convex objectives, i.e., $\exists \mu > 0$ such that, for $f: \mathbb{R}^n \rightarrow \mathbb{R}$, 

\begin{equation}\label{eq:strconvexity_def}
f(x) - f(y) \leq \nabla f(x)^T (x-y) - \frac{\mu}{2}\|x-y\|_{2}^{2}
\end{equation}

\noindent
for all $x,y \in \mathbb{R}^n$ \cite{Bub15}. Note that for $\mu$-strongly convex functions per \eqref{eq:strconvexity_def}, the secant condition is guaranteed to be satisfied, $H_k \succ 0$ for all $k$, and $p_k$ is ensured to be a descent direction. We first provide convergence analysis under the Polyak--\L{}ojasiewicz (PL) condition, which any $\mu$-strongly convex objective necessarily satisfies.

\begin{theorem}[Global Linear Convergence under the Polyak--\L{}ojasiewicz Condition]\label{thm:pl_convergence}
Suppose the uniform descent lemma (Lemma 3.1) holds, and let $f_{\inf} \triangleq \inf_{x \in \Omega} f(x) > -\infty$. Suppose $f$ satisfies the $\mu_{\mathrm{PL}}$-Polyak--\L{}ojasiewicz (PL) condition on $\Omega$, i.e., there exists $\mu_{\mathrm{PL}} > 0$ such that
\begin{equation}\label{eq:pl_def}
\frac{1}{2}\|\nabla f(x)\|_2^2 \ge \mu_{\mathrm{PL}}\bigl(f(x) - f_{\inf}\bigr), \qquad \forall x \in \Omega.
\end{equation}
Then the iterates $\{x_k\}_{k=0}^\infty$ generated by Two-Sided L-BFGS satisfy, for all $T \ge 0$,
\begin{equation}\label{eq:pl_rate}
f(x_T) - f_{\inf} \le \rho^T \bigl(f(x_0) - f_{\inf}\bigr), \qquad \rho \triangleq 1 - \frac{2\mu_{\mathrm{PL}} \, c_1(1 - c_2)}{\beta \, \kappa_{\max}^2} \in (0, 1).
\end{equation}
In particular, for any tolerance $\varepsilon \in \bigl(0, f(x_0) - f_{\inf}\bigr)$, to achieve $f(x_T) - f_{\inf} \le \varepsilon$, Two-Sided L-BFGS requires at most
\begin{equation}\label{eq:pl_complexity}
T \le \left\lceil \frac{\beta \, \kappa_{\max}^2}{2\mu_{\mathrm{PL}} \, c_1(1 - c_2)} \ln\!\left(\frac{f(x_0) - f_{\inf}}{\varepsilon}\right) \right\rceil
\end{equation}
iterations, where the algorithmic conditioning factor $\kappa_{\max} = \kappa_{\max}(m, \epsilon, M)$ is independent of the ambient dimension $n$.
\end{theorem}

\begin{proof}
First, we verify that $\rho \in (0, 1)$. Since $\mu_{\mathrm{PL}}, c_1, 1 - c_2, \beta, \kappa_{\max} > 0$, we immediately have $\rho < 1$. Moreover, $\beta$-smoothness and the $\mu_{\mathrm{PL}}$-PL condition imply $\mu_{\mathrm{PL}} \le \beta$; combined with $0 < c_1 < c_2 < 1$ (so $c_1(1 - c_2) < 1/4$) and $\kappa_{\max} = M_1 / m_1 > 1$, we obtain
\[
\frac{2\mu_{\mathrm{PL}} \, c_1(1 - c_2)}{\beta \, \kappa_{\max}^2} < 2 \cdot 1 \cdot \frac{1}{4} \cdot 1 = \frac{1}{2} < 1,
\]
and hence $\rho \in (1/2, 1) \subseteq (0, 1)$. \\
\\
Now consider any iteration $k \ge 0$. By Lemma 3.1, $x_k \in \Omega$. If $\nabla f(x_k) = 0$, then \eqref{eq:pl_def} implies $f(x_k) = f_{\inf}$; the algorithm terminates with $x_{k+1} = x_k$, so $f(x_{k+1}) - f_{\inf} = 0 \le \rho\bigl(f(x_k) - f_{\inf}\bigr)$. If $\nabla f(x_k) \neq 0$, combining the single-step decrease \eqref{eq:single_step_decrease} with the PL inequality \eqref{eq:pl_def} yields
\[
f(x_k) - f(x_{k+1}) \ge \frac{c_1(1 - c_2)}{\beta \, \kappa_{\max}^2} \|\nabla f(x_k)\|_2^2 \ge \frac{2\mu_{\mathrm{PL}} \, c_1(1 - c_2)}{\beta \, \kappa_{\max}^2} \bigl(f(x_k) - f_{\inf}\bigr).
\]
Rewriting the left-hand side as $\bigl(f(x_k) - f_{\inf}\bigr) - \bigl(f(x_{k+1}) - f_{\inf}\bigr)$ and rearranging gives
\[
f(x_{k+1}) - f_{\inf} \le \rho \bigl(f(x_k) - f_{\inf}\bigr).
\]
Unrolling this recursion from $k = 0$ to $T - 1$ establishes \eqref{eq:pl_rate} for all $T \ge 0$ (with $T = 0$ holding trivially). Applying the elementary inequality $1 - t \le e^{-t}$ gives
\[
f(x_T) - f_{\inf} \le \exp\!\left(-\frac{2\mu_{\mathrm{PL}} \, c_1(1 - c_2)}{\beta \, \kappa_{\max}^2} T\right)\bigl(f(x_0) - f_{\inf}\bigr).
\]
For any $\varepsilon \in \bigl(0, f(x_0) - f_{\inf}\bigr)$, setting the right-hand side at most $\varepsilon$ and taking natural logarithms yields \eqref{eq:pl_complexity}.
\end{proof}

\begin{corollary}[Global Linear Convergence for Strongly Convex Objectives]\label{cor:strconvex_rate}
Suppose the uniform descent lemma (Lemma 3.1) holds and $f$ is $\mu$-strongly convex on $\Omega$ in the sense of \eqref{eq:strconvexity_def}, with unique global minimizer $x^* \in \Omega$. Then $f$ satisfies the PL condition \eqref{eq:pl_def} with $\mu_{\mathrm{PL}} = \mu$, so \eqref{eq:pl_rate} and \eqref{eq:pl_complexity} hold with $\mu_{\mathrm{PL}} = \mu$ and $f_{\inf} = f(x^*)$. Moreover, the iterates converge $R$-linearly to $x^*$:
\begin{equation}\label{eq:strconvex_iter_rate}
\|x_K - x^*\|_2 \le \sqrt{\frac{2}{\mu}\bigl(f(x_0) - f(x^*)\bigr)} \, \rho^{K/2} \qquad \forall K \ge 0.
\end{equation}
\end{corollary}

\begin{proof}
Fix any $x \in \Omega$. Completing the square on the right-hand side of \eqref{eq:strconvexity_def} with $y = x^*$ yields

\begin{multline}
f(x) - f(x^*) \le \nabla f(x)^T (x - x^*) - \frac{\mu}{2}\|x - x^*\|_2^2 = \\ \frac{1}{2\mu}\|\nabla f(x)\|_2^2 - \frac{\mu}{2}\left\|x - x^* - \frac{1}{\mu}\nabla f(x)\right\|_2^2 \le \frac{1}{2\mu}\|\nabla f(x)\|_2^2, 
\end{multline}

\noindent
which is precisely \eqref{eq:pl_def} with $\mu_{\mathrm{PL}} = \mu$. Thus Theorem~\ref{thm:pl_convergence} applies directly. Finally, swapping $x$ and $y$ in \eqref{eq:strconvexity_def} and setting $x = x^*$ (where $\nabla f(x^*) = 0$) and $y = x_K$ gives $f(x^*) - f(x_K) \le -\frac{\mu}{2}\|x_K - x^*\|_2^2$, i.e., $\|x_K - x^*\|_2^2 \le \frac{2}{\mu}(f(x_K) - f(x^*))$. Substituting \eqref{eq:pl_rate} and taking square roots establishes \eqref{eq:strconvex_iter_rate}.
\end{proof}

\subsection{Eventual Envelope Acceptance Guarantee}

The practical question of the sensitivity of Two-Sided L-BFGS to its $[\epsilon, M]$ envelope hyperparameters remains. As we noted before, too conservative of tuning of $[\epsilon, M]$ may entail Two-Sided L-BFGS rejecting valid curvature updates and thus slowing its convergence to that of gradient descent \cite{Li26}. We show that as long as $[\epsilon, M]$ are tuned such that, for the Hessian at any non-degenerate local minimizer $x^*$, $\epsilon$ less than its minimum eigenvalue and $M$ greater than its maximum eigenvalue ensures that valid secant pairs remain in the memory buffer.

\begin{theorem}[Eventual Envelope Acceptance]
Let $f : \mathbb{R}^n \to \mathbb{R}$ be twice continuously differentiable, and suppose $\{x_k\}_{k=0}^\infty$ is generated by Two-Sided L-BFGS. Suppose further that $\{x_k\}$ converges to a non-degenerate local minimizer $x^*$ at which $\nabla^2 f(x^*) \succ 0$, and let $\mu_{\min} := \lambda_{\min}(\nabla^2 f(x^*)) > 0$ and $\mu_{\max} := \lambda_{\max}(\nabla^2 f(x^*)) > 0$. If the envelope hyperparameters satisfy

\begin{equation}
\epsilon < \mu_{\min} \qquad \text{and} \qquad M > \mu_{\max},
\end{equation}

\noindent
then there exists iteration index $K_0 \ge 0$ such that for all $k \ge K_0$, the secant pair $(s_k, y_k)$ strictly satisfies both sides of the geometric envelope

\begin{equation}
\frac{y_k^T s_k}{\|s_k\|^2} > \epsilon \qquad \text{and} \qquad \frac{\|y_k\|^2}{y_k^T s_k} < M,
\end{equation}

\noindent
so consequently, no updates are skipped for $k \ge K_0$, and for all $k \ge K_0 + m$ the memory buffer contains the $m$ most recent consecutive secant pairs.
\end{theorem}

\begin{proof}
Since $\nabla^2 f$ is continuous and $\epsilon < \mu_{\min} \le \mu_{\max} < M$, choose constants $\tilde{\mu}$ and $\tilde{L}$ such that $\epsilon < \tilde{\mu} < \mu_{\min}$ and $\mu_{\max} < \tilde{L} < M$. By continuity of the eigenvalues of $\nabla^2 f(x)$, there exists a radius $\delta > 0$ such that on the closed Euclidean ball $\mathcal{B}_\delta \triangleq \{x \in \mathbb{R}^n : \|x - x^*\| \le \delta\}$, we have
\begin{equation}
\tilde{\mu} I_n \preceq \nabla^2 f(x) \preceq \tilde{L} I_n \qquad \forall x \in \mathcal{B}_\delta.
\end{equation}
Because $x_k \to x^*$, there exists an index $K_0 \ge 0$ such that $x_k \in \mathcal{B}_\delta$ for all $k \ge K_0$. For any $k \ge K_0$, both $x_k$ and $x_{k+1} = x_k + s_k$ belong to the convex set $\mathcal{B}_\delta$, so the entire line segment $x_k + t s_k$ ($t \in [0, 1]$) lies in $\mathcal{B}_\delta$. Defining the integrated average Hessian
\[
\overline{G}_k \triangleq \int_0^1 \nabla^2 f(x_k + t s_k) \, dt,
\]
which follows from the integral form of Taylor's theorem \cite{NW06}, it follows that $\tilde{\mu} I_n \preceq \overline{G}_k \preceq \tilde{L} I_n$ and $y_k = \nabla f(x_{k+1}) - \nabla f(x_k) = \overline{G}_k s_k$. (Note that $s_k \neq 0$ whenever $\nabla f(x_k) \neq 0$ since $H_k \succ 0$ and $\alpha_k > 0$.) Evaluating the lower envelope ratio gives
\[
\frac{y_k^T s_k}{\|s_k\|^2} = \frac{s_k^T \overline{G}_k s_k}{\|s_k\|^2} \ge \lambda_{\min}(\overline{G}_k) \ge \tilde{\mu} > \epsilon.
\]
For the upper envelope ratio, since $\overline{G}_k$ is SPD, set $z_k \triangleq \overline{G}_k^{1/2} s_k \neq 0$. Then
\[
\frac{\|y_k\|^2}{y_k^T s_k} = \frac{s_k^T \overline{G}_k^2 s_k}{s_k^T \overline{G}_k s_k} = \frac{z_k^T \overline{G}_k z_k}{\|z_k\|^2} \le \lambda_{\max}(\overline{G}_k) \le \tilde{L} < M.
\]
Hence, every secant pair $(s_k, y_k)$ for $k \ge K_0$ satisfies the $[\epsilon, M]$ geometric envelope strictly. Since every secant pair generated for $k \ge K_0$ is accepted without skipping, after $m$ consecutive iterations (i.e., $\forall k \ge K_0 + m$) all earlier pairs have been evicted from the FIFO memory buffer of depth $m$, leaving precisely the $m$ most recent consecutive pairs.
\end{proof}

\subsection{Summary of Convergence Properties of Two-Sided L-BFGS}

\noindent
We summarize the results of our convergence analysis as follows:

\begin{table}[H]
\centering
\caption{Summary of non-asymptotic convergence rates and iteration complexities for Two-Sided L-BFGS, where $\kappa_{\max} \triangleq \kappa_{\max}(m, \epsilon, M) = M_1/m_1$ is independent of the ambient dimension $n$, $\Delta_0 \triangleq f(x_0) - f_{\inf}$, and $0 < c_1 < c_2 < 1$ are the strong Wolfe constants.}
\label{tab:convergence_summary}
\renewcommand{\arraystretch}{1.45}
\resizebox{\textwidth}{!}{%
\begin{tabular}{@{}llll@{}}
\toprule
\textbf{Objective Class} & \textbf{Metric} & \textbf{Non-Asymptotic Rate} & \textbf{Complexity for $\varepsilon$-Accuracy} \\
\midrule
Smooth Nonconvex & $\min_{0 \le k < K} \|\nabla f(x_k)\|_2$ & $\displaystyle O\!\left(\kappa_{\max}\sqrt{\frac{\beta \Delta_0}{c_1(1-c_2) K}}\right)$ & $\displaystyle \left\lceil \frac{\beta \kappa_{\max}^2 \Delta_0}{c_1(1-c_2)\varepsilon^2} \right\rceil$ \\
\addlinespace[4pt]
$\mu_{\mathrm{PL}}$-PL & $f(x_K) - f_{\inf}$ & $\displaystyle \Delta_0 \left(1 - \frac{2\mu_{\mathrm{PL}} c_1(1-c_2)}{\beta \kappa_{\max}^2}\right)^{\!K}$ & $\displaystyle \left\lceil \frac{\beta \kappa_{\max}^2}{2\mu_{\mathrm{PL}} c_1(1-c_2)} \ln\!\left(\frac{\Delta_0}{\varepsilon}\right) \right\rceil$ \\
\addlinespace[4pt]
$\mu$-Strongly Convex & $f(x_K) - f(x^*)$ & $\displaystyle \Delta_0 \left(1 - \frac{2\mu c_1(1-c_2)}{\beta \kappa_{\max}^2}\right)^{\!K}$ & $\displaystyle \left\lceil \frac{\beta \kappa_{\max}^2}{2\mu c_1(1-c_2)} \ln\!\left(\frac{\Delta_0}{\varepsilon}\right) \right\rceil$ \\
\addlinespace[4pt]
$\mu$-Strongly Convex & $\|x_K - x^*\|_2$ & $\displaystyle \sqrt{\frac{2\Delta_0}{\mu}} \left(1 - \frac{2\mu c_1(1-c_2)}{\beta \kappa_{\max}^2}\right)^{\!K/2}$ & $\displaystyle \left\lceil \frac{\beta \kappa_{\max}^2}{\mu c_1(1-c_2)} \ln\!\left(\frac{\sqrt{2\Delta_0/\mu}}{\varepsilon}\right) \right\rceil$ \\
\addlinespace[4pt]
\begin{tabular}[t]{@{}l@{}}Local Nondegenerate\\($\epsilon < \mu_{\min} \le \mu_{\max} < M$)\end{tabular} & $f(x_{k+1}) - f(x^*)$ ($k \ge K_0$) & $\displaystyle \rho^{k-K_0}\bigl(f(x_{K_0}) - f(x^*)\bigr)$\textsuperscript{$\dagger$} & \begin{tabular}[t]{@{}l@{}}Eventual envelope acceptance\\($\forall k \ge K_0$), $R$-linear in $k$\end{tabular} \\
\bottomrule
\end{tabular}%
}
\vspace{2pt}
\begin{flushleft}
\footnotesize\textsuperscript{$\dagger$}Here $\rho \triangleq 1 - \frac{2\tilde{\mu} c_1(1-c_2)}{\beta \kappa_{\max}^2} \in (1/2, 1)$ for any $\tilde{\mu} \in (\epsilon, \mu_{\min})$.
\end{flushleft}
\end{table}

\section{Numerical Experiments with Scientific Computing Applications}

We evaluate Two-Sided L-BFGS on two scientific computing benchmarks: (1) 2D \\ Ginzburg--Landau superconducting vortex lattice minimization across refined meshes, and (2) 3D Lennard--Jones molecular cluster relaxation subject to $r^{-12}$ steric singularities. Our experiments directly assess three empirical properties theoretically predicated by our spectral and convergence analysis results:
\begin{enumerate}
    \item \textbf{Prevention of line-search stagnation:} eliminating iterations that exhaust the line-search evaluation budget or collapse to negligible step sizes ($\alpha_k \le 10^{-14}$).
    \item \textbf{Inverse Hessian conditioning:} keeping $\kappa_2(H_{k+1})$ uniformly bounded independently of the ambient dimension $n$, with eventual envelope acceptance near local minimizers.
    \item \textbf{Wall-clock convergence:} achieving faster total runtime and fewer gradient evaluations than competing first-order and quasi-Newton baselines.
\end{enumerate}

\subsection{Experimental Setup and Baselines}

All methods are implemented in double precision (\texttt{float64}) and benchmarked on identical hardware and initializations, using a NVIDIA T4 GPU remotely accessed via Google Colab. We compare Two-Sided L-BFGS against three established baselines:
\begin{itemize}
    \item \textbf{L-BFGS (OS):} Standard L-BFGS with Oren--Spedicato initial scaling $\gamma_k = \frac{s_{k-1}^T y_{k-1}}{y_{k-1}^T y_{k-1}}$ and no curvature safeguard.
    \item \textbf{L-BFGS (LF):} L-BFGS with the Li--Fukushima one-sided cautious update rule, accepting $(s_k, y_k)$ only when $\frac{y_k^T s_k}{\|s_k\|_2^2} \ge \epsilon \|\nabla f(x_k)\|_2^\alpha$ (with $\alpha \in \{0, 1\}$).
    \item \textbf{HZ-CG:} The Hager--Zhang nonlinear conjugate gradient method \cite{HZ05}, which guarantees descent independent of the line search.
    \item \textbf{Two-Sided L-BFGS:} The proposed method enforcing the geometric curvature envelope $[\epsilon, M]$ on both $\frac{y_k^T s_k}{\|s_k\|_2^2}$ and $\frac{\|y_k\|_2^2}{y_k^T s_k}$.
\end{itemize}

All L-BFGS variants use memory depth $m = 10$, default envelope parameters $\epsilon = 10^{-6}$ and $M = 10^6$ (with initial scaling $\gamma_0 = 1$ and subsequent $\gamma_{k+1}$ safeguarded to $[1/M, 1/\epsilon]$), and a strong Wolfe line search with $c_1 = 10^{-4}$, $c_2 = 0.9$, initial trial step $\alpha_k^{(0)} = 1$, and a cap of $N_{\mathrm{ls}} = 25$ line-search evaluations per iteration. Runs terminate when $\|\nabla f(x_k)\|_2 \le 10^{-8} \max\{1, \|\nabla f(x_0)\|_2\}$ or at $K_{\max} = 5000$ iterations. At every iteration $k$, we record:
\begin{itemize}
    \item \textbf{Wall-clock time (s)} and total function/gradient evaluations ($N_{\mathrm{fg}}$).
    \item \textbf{Line-search stagnation count ($N_{\mathrm{stag}}$):} the number of iterations that hit $N_{\mathrm{ls}} = 25$ or return $\alpha_k \le 10^{-14}$.
    \item \textbf{Exact inverse Hessian condition number $\kappa_2(H_{k+1})$:} evaluated in $O(m^3)$ time via the reduced $d_k \times d_k$ matrix $\widetilde{H}_{k+1}$ from Lemma~1, avoiding formation of the dense $n \times n$ operator.
    \item \textbf{Curvature-filter activity:} the empirical ratios $r_k^{\mathrm{low}} \triangleq \frac{y_k^T s_k}{\|s_k\|_2^2}$ and $r_k^{\mathrm{up}} \triangleq \frac{\|y_k\|_2^2}{y_k^T s_k}$, cumulative skip rate, and last skipped iteration $K_0$.
\end{itemize}

\noindent
The source code for the numerical experiments is publically available at the following GitHub repository: \href{https://github.com/donlipdx-engr/Two-Sided-L-BFGS}{https://github.com/donlipdx-engr/Two-Sided-L-BFGS}.

\subsection{Benchmark 1: 2D Ginzburg--Landau Superconducting Vortex Lattice}

We minimize the discretized 2D Ginzburg--Landau free-energy functional for a complex superconducting order parameter $\psi(x) = u(x) + i v(x)$ in an applied magnetic field represented by the vector potential $A(x)$ on a periodic domain $\Omega_{\mathrm{pde}} = [0, L]^2$, i.e.,

\begin{equation}\label{eq:gl_energy}
\mathcal{E}(\psi) \triangleq \int_{\Omega_{\mathrm{pde}}} \left(\frac{1}{2}\bigl\|(-i\nabla - A(x))\psi(x)\bigr\|_2^2 + \frac{\kappa_{\mathrm{GL}}^2}{4}\bigl(|\psi(x)|^2 - 1\bigr)^2\right) dx,
\end{equation}

\noindent
where $\kappa_{\mathrm{GL}} > 0$ is the Ginzburg--Landau parameter governing the transition between type-I and type-II superconductivity. Optimization of \eqref{eq:gl_energy} is a pertinent problem in computational physics, directly relevant across condensed matter physics, nuclear fusion, quantum computing, and high-energy accelerator physics. Discretizing $\Omega_{\mathrm{pde}}$ on a uniform $N \times N$ periodic mesh with gauge-invariant link variables yields a smooth, non-convex real optimization problem $f_{\mathrm{GL}} : \mathbb{R}^n \to \mathbb{R}$ with ambient dimension $n = 2N^2$. We evaluate refined meshes $N \in \{32, 64, 128, 256\}$ (corresponding to $n \in \{2{,}048, \, 8{,}192, \, 32{,}768, \, 131{,}072\}$) to test both dimension-independent conditioning and scalability. This benchmark naturally stresses both sides of the $[\epsilon, M]$ geometric envelope in Two-Sided L-BFGS, since near-zero Goldstone/gauge-like modes produce flat directions that challenge the lower curvature floor $\epsilon$, while mesh refinement introduces high-frequency stiffness that challenges $\beta$ and the upper ceiling $M$. \\
\\
We discretize $\Omega_{\mathrm{pde}} = [0, L]^2$ on a uniform $N \times N$ grid with spacing $h = L/N$, storing the complex order parameter at cell nodes as $\psi_{j,l} \approx \psi(jh, lh)$ for $j, l \in \{0, \dots, N-1\}$. Rather than applying naive finite differences to the covariant derivative $(-i\nabla - A)\psi$, which breaks discrete gauge invariance and can introduce spurious lattice pinning, we employ the standard gauge-invariant link-variable (Peierls substitution) formulation \cite{Peierls1933}, \cite{Wilson1974}. Specifically, we associate complex phase factors with the horizontal and vertical grid edges:

\begin{equation}\label{eq:gl_links}
U_{j,l}^x \triangleq \exp\!\left(-i \int_{jh}^{(j+1)h} A_x(s, lh)\,ds\right), \qquad
U_{j,l}^y \triangleq \exp\!\left(-i \int_{lh}^{(l+1)h} A_y(jh, s)\,ds\right).
\end{equation}

\noindent
The discrete Ginzburg--Landau free energy is then given by

\begin{multline}\label{eq:gl_discrete}
f_{\mathrm{GL}}(\psi) \triangleq h^2 \sum_{j,l=0}^{N-1} \Biggl[
\frac{1}{2h^2}\left(\bigl|U_{j,l}^x \psi_{j+1,l} - \psi_{j,l}\bigr|^2 + \bigl|U_{j,l}^y \psi_{j,l+1} - \psi_{j,l}\bigr|^2\right)
+ \\ \frac{\kappa_{\mathrm{GL}}^2}{4}\bigl(|\psi_{j,l}|^2 - 1\bigr)^2
\Biggr], 
\end{multline}

\noindent
subject to quasi-periodic (magnetic) boundary conditions $\psi_{j+N,l} = e^{i\chi_x(l)}\psi_{j,l}$ and $\psi_{j,l+N} = e^{i\chi_y(j)}\psi_{j,l}$ compatible with the uniform applied field $B = \nabla \times A$ and integer magnetic flux quantization $\Phi = B L^2 = 2\pi n_{\mathrm{v}}$ ($n_{\mathrm{v}} \in \mathbb{Z}$). Identifying $\psi_{j,l} = u_{j,l} + i v_{j,l}$ with a real vector $x = (u, v) \in \mathbb{R}^{2N^2}$ yields a smooth, non-convex optimization problem of ambient dimension $n = 2N^2$ whose exact analytical gradient is computed in $O(n)$ operations.

\begin{table}[H]
\centering
\caption{Comparison on the 2D Ginzburg--Landau superconducting vortex lattice benchmark \eqref{eq:gl_energy} across refined meshes ($n = 2N^2$, $\kappa_{\mathrm{GL}} = 2.0$, $m = 10$, $\epsilon = 10^{-6}$, $M = 10^6$). We report wall-clock time, iterations ($K$), line-search stagnation events ($N_{\mathrm{stag}}$), peak empirical condition number $\max_k \kappa_2(H_{k+1})$, and the last skipped iteration $K_0$ (``---'' indicates no skipped updates). Note that HZ-CG reached the iteration cap $K_{\max} = 5000$ on all meshes without converging.}
\label{tab:gl_results}
\renewcommand{\arraystretch}{1.25}
\resizebox{\textwidth}{!}{%
\begin{tabular}{@{}lrrrrrr@{}}
\toprule
Method / Mesh Size & $n = 2N^2$ & Time (s) & Iters ($K$) & $N_{\mathrm{stag}}$ & $\max_k \kappa_2(H_{k+1})$ & Last Skip $K_0$ \\
\midrule
L-BFGS (OS), $N = 64$          & 8,192   & 27.100    & 660   & 0     & $3.02 \times 10^4$ & --- \\
L-BFGS (LF), $N = 64$          & 8,192   & 16.980    & 660   & 0     & $3.02 \times 10^4$ & --- \\
HZ-CG, $N = 64$                & 8,192   & 47.840    & 4,999 & 4,564 & ---                & --- \\
Two-Sided L-BFGS, $N = 64$     & 8,192   & 16.481    & 660   & 0     & $3.02 \times 10^4$ & --- \\
\midrule
L-BFGS (OS), $N = 128$         & 32,768  & 145.546   & 1,215 & 0     & $9.49 \times 10^4$ & --- \\
L-BFGS (LF), $N = 128$         & 32,768  & 141.612   & 1,215 & 0     & $9.49 \times 10^4$ & --- \\
HZ-CG, $N = 128$               & 32,768  & 201.506   & 4,999 & 4,923 & ---                & --- \\
Two-Sided L-BFGS, $N = 128$    & 32,768  & 149.622   & 1,215 & 0     & $9.49 \times 10^4$ & --- \\
\midrule
L-BFGS (OS), $N = 256$         & 131,072 & 1,262.153 & 2,189 & 0     & $1.71 \times 10^5$ & --- \\
L-BFGS (LF), $N = 256$         & 131,072 & 1,258.869 & 2,189 & 0     & $1.71 \times 10^5$ & --- \\
HZ-CG, $N = 256$               & 131,072 & 789.912   & 4,999 & 4,985 & ---                & --- \\
Two-Sided L-BFGS, $N = 256$    & 131,072 & 1,298.586 & 2,189 & 0     & $1.71 \times 10^5$ & --- \\
\bottomrule
\end{tabular}%
}
\end{table}

\begin{figure}[H]
    \centering
    \includegraphics[width=1\linewidth]{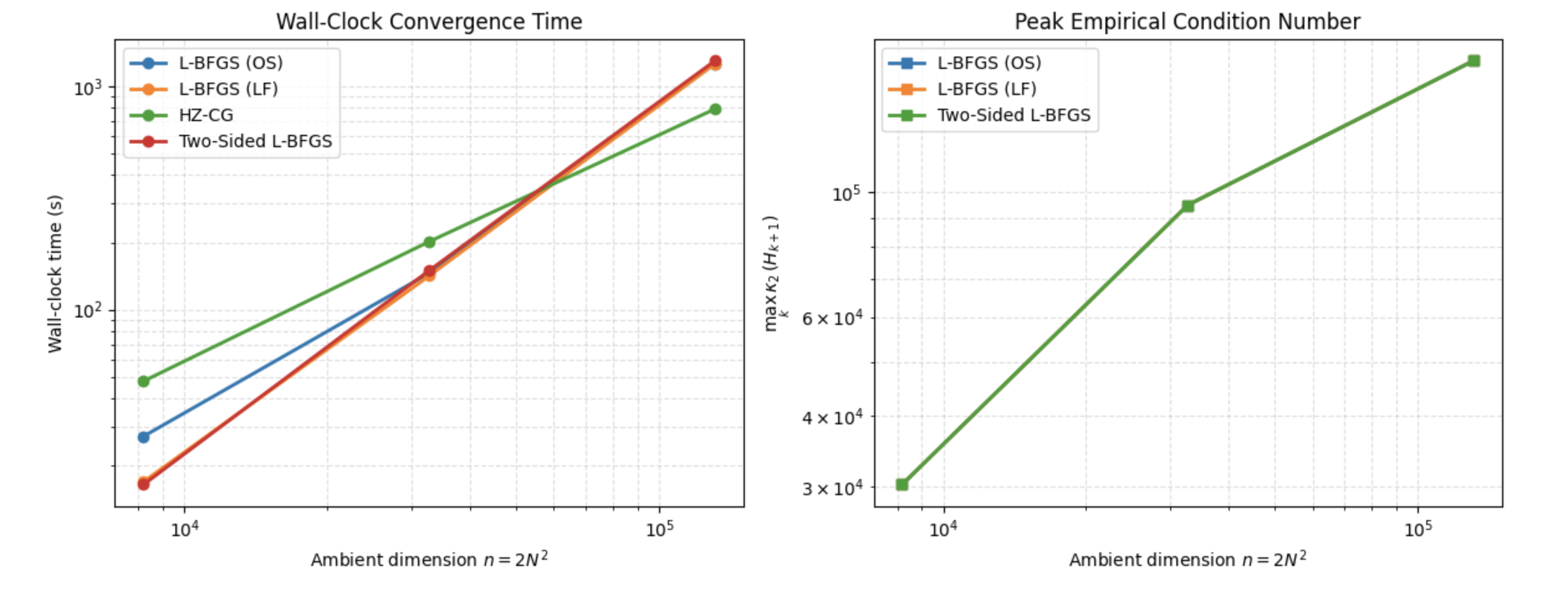}
    \caption{Wall-clock convergence time and peak empirical condition number $\max_k \kappa_2(H_{k+1})$ both as a function of ambient dimension for Ginzberg-Landau for the four methods.  HZ-CG did not converge; it hit the 4,999-iteration cap with 4,985 line-search stagnations (99.7\% of iterations), whereas all three L-BFGS variants converged cleanly to the $10^{-8}$ gradient tolerance in 2,189 iterations with 0 stagnations. Its lower runtime at $N = 256$ reflects the lower per-iteration cost of CG while failing to actually yield descent. For the plot of $\max_k \kappa_2(H_{k+1})$, all three curves sit identically on top of one another.}
\end{figure}

\subsection{Benchmark 2: 3D Lennard--Jones Molecular Cluster Relaxation}

As a second testbed featuring severe non-convexity, near-zero rigid-body modes, and $r^{-12}$ steric singularities, we minimize the reduced Lennard--Jones potential for $N_a$ atoms in $\mathbb{R}^3$. Letting $x = (r_1, \dots, r_{N_a}) \in \mathbb{R}^{3N_a}$ denote atomic coordinates ($n = 3N_a$), the potential energy is

\begin{equation}\label{eq:lj_potential}
f_{\mathrm{LJ}}(x) \triangleq 4 \sum_{1 \le i < j \le N_a} \left(\frac{1}{\|r_i - r_j\|_2^{12}} - \frac{1}{\|r_i - r_j\|_2^6}\right).
\end{equation}

\noindent
Minimization of \eqref{eq:lj_potential} has practical uses in computational (bio)chemistry, such as for protein folding simulation \cite{Clementi1999Folding}. We evaluate cluster sizes $N_a \in \{13, 25, 38, 55\}$ ($n \in \{39, 75, 114, 165\}$), initialized from random configurations inside a cubic bounding box of side length $2.5 N_a^{1/3}$ with a minimum inter-atomic separation guard to prevent floating-point overflow at $k = 0$. During early relaxation, close atomic approaches generate extreme positive curvature from the $r^{-12}$ repulsive core, directly triggering the upper ceiling $M$ in Two-Sided L-BFGS. 

\begin{table}[H]
\centering
\caption{Comparison on the 3D Lennard--Jones molecular cluster benchmark ($n = 3N_a$, averaged over 5 random initializations with $\mathrm{min\_sep} = 0.72$, $m = 10$, $\epsilon = 10^{-6}$, $M = 10^6$). We report average wall-clock time, iterations ($K$), final potential energy ($f_{\mathrm{LJ}}$), line-search stagnations ($N_{\mathrm{stag}}$), peak empirical condition number $\max_k \kappa_2(H_{k+1})$, and extremal Rayleigh ratios ($r_{\mathrm{lo}} = \min y_k^\top s_k / \|s_k\|_2^2$, $r_{\mathrm{up}} = \max \|y_k\|_2^2 / (y_k^\top s_k)$). At $N_a = 38$, where both safeguards are breached ($r_{\mathrm{lo}} < \epsilon$ and $r_{\mathrm{up}} > M$), Two-Sided L-BFGS reduces the peak condition number by $45\times$ relative to OS and LF.}
\label{tab:lj_results}
\renewcommand{\arraystretch}{1.2}
\resizebox{\textwidth}{!}{%
\begin{tabular}{@{}lrrrrrrr@{}}
\toprule
Method / Cluster Size & $n = 3N_a$ & Time (s) & Iters ($K$) & $f_{\mathrm{LJ}}$ & $N_{\mathrm{stag}}$ & $\max_k \kappa_2(H_{k+1})$ & $(r_{\mathrm{lo}},\, r_{\mathrm{up}})$ \\
\midrule
L-BFGS (OS), $N_a = 13$       & 39  & 6.49  & 2,141.0 & $-33.88$  & 1,912.0 & $1.08 \times 10^6$  & $(6.6\times 10^{-3},\, 2.5\times 10^3)$ \\
L-BFGS (LF), $N_a = 13$       & 39  & 6.12  & 2,141.0 & $-33.88$  & 1,912.0 & $1.08 \times 10^6$  & $(6.6\times 10^{-3},\, 2.5\times 10^3)$ \\
HZ-CG, $N_a = 13$             & 39  & 7.87  & 3,214.2 & $-33.67$  & 2,652.6 & ---                 & --- \\
Two-Sided L-BFGS, $N_a = 13$  & 39  & 6.12  & 2,141.0 & $-33.88$  & 1,912.0 & $1.08 \times 10^6$  & $(6.6\times 10^{-3},\, 2.5\times 10^3)$ \\
\midrule
L-BFGS (OS), $N_a = 25$       & 75  & 10.05 & 2,351.0 & $-88.08$  & 1,822.2 & $1.29 \times 10^{14}$ & $(1.5\times 10^{-6},\, 2.0\times 10^5)$ \\
L-BFGS (LF), $N_a = 25$       & 75  & 10.04 & 2,351.0 & $-88.08$  & 1,822.2 & $1.29 \times 10^{14}$ & $(1.5\times 10^{-6},\, 2.0\times 10^5)$ \\
HZ-CG, $N_a = 25$             & 75  & 7.95  & 3,049.8 & $-83.88$  & 1,418.0 & ---                 & --- \\
Two-Sided L-BFGS, $N_a = 25$  & 75  & 9.99  & 2,351.0 & $-88.08$  & 1,822.2 & $1.29 \times 10^{14}$ & $(1.5\times 10^{-6},\, 2.0\times 10^5)$ \\
\midrule
L-BFGS (OS), $N_a = 38$       & 114 & 9.68  & 1,755.2 & $-158.19$ & 880.2   & $6.84 \times 10^{15}$ & $(3.3\times 10^{-7},\, 1.2\times 10^6)$ \\
L-BFGS (LF), $N_a = 38$       & 114 & 9.43  & 1,755.2 & $-158.19$ & 880.2   & $6.84 \times 10^{15}$ & $(3.3\times 10^{-7},\, 1.2\times 10^6)$ \\
HZ-CG, $N_a = 38$             & 114 & 9.69  & 3,967.6 & $-143.47$ & 622.8   & ---                 & --- \\
\textbf{Two-Sided L-BFGS, $N_a = 38$} & \textbf{114} & \textbf{9.30} & \textbf{1,757.8} & $\mathbf{-158.19}$ & \textbf{880.2} & $\mathbf{1.50 \times 10^{14}}$ & $(3.3\times 10^{-7},\, 1.2\times 10^6)$ \\
\midrule
L-BFGS (OS), $N_a = 55$       & 165 & 4.39  & 1,561.2 & $-240.69$ & 0.0     & $8.50 \times 10^{12}$ & $(9.8\times 10^{-7},\, 1.8\times 10^5)$ \\
L-BFGS (LF), $N_a = 55$       & 165 & 4.75  & 1,561.2 & $-240.69$ & 0.0     & $8.50 \times 10^{12}$ & $(9.8\times 10^{-7},\, 1.8\times 10^5)$ \\
HZ-CG, $N_a = 55$             & 165 & 13.12 & 4,999.0 & $-228.62$ & 0.0     & ---                 & --- \\
Two-Sided L-BFGS, $N_a = 55$  & 165 & 4.83  & 1,565.6 & $-240.70$ & 0.0     & $1.25 \times 10^{13}$ & $(9.8\times 10^{-7},\, 2.4\times 10^5)$ \\
\bottomrule
\end{tabular}%
}
\end{table}

\begin{figure}[H]
    \centering
    \includegraphics[width=1\linewidth]{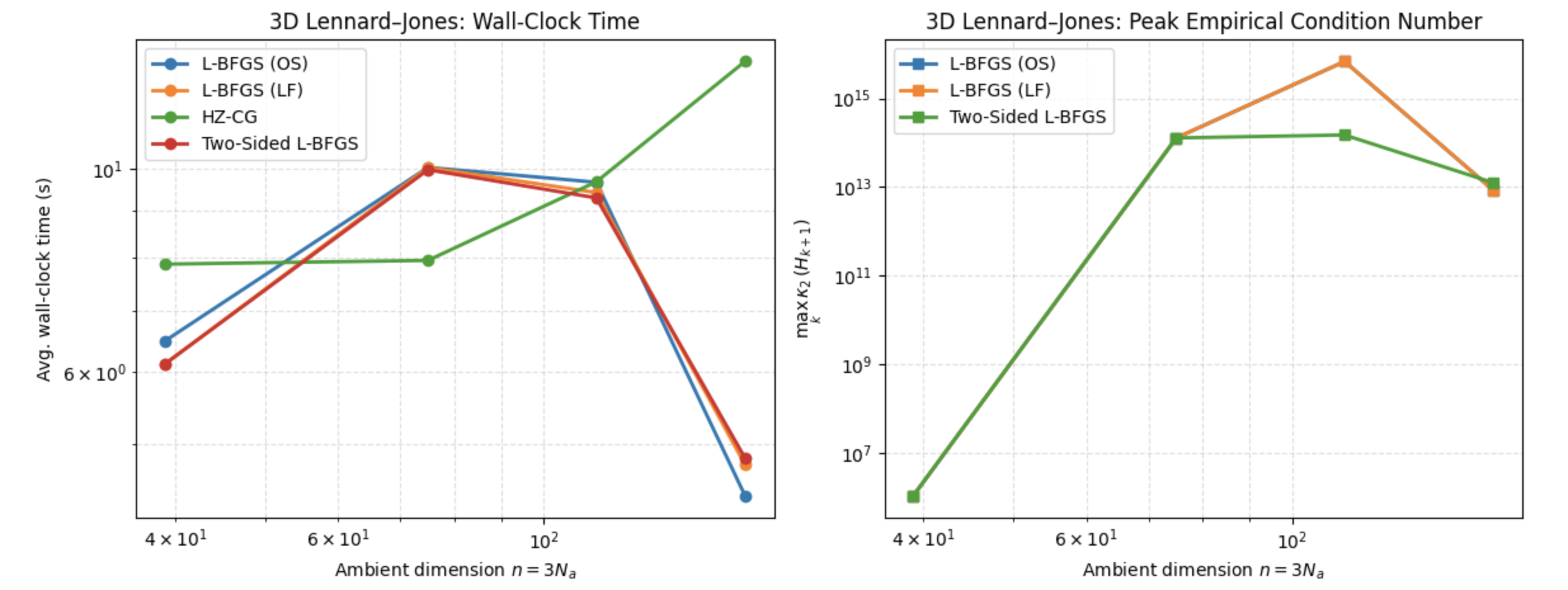}
    \caption{Wall-clock convergence time and peak empirical condition number $\max_k \kappa_2(H_{k+1})$ both as a function of ambient dimension for Lennard-Jones for the four methods. Two-Sided L-BFGS was the fastest method at $N_a = 38$ (9.30s vs. 9.43s LF, 9.68s OS, 9.69s HZ-CG) and reached the same minimum energy (-158.19). Both L-BFGS (OS) and L-BFGS (LF) spiked $\max_k \kappa_2(H_{k+1})$ to 6.84e+15 (right at the float64 machine-precision cliff), whereas Two-Sided L-BFGS capped it at 1.50e+14.}
\end{figure}

\subsection{Ablation Studies \& Sensitivity Analysis}

We continue our numerical experiments to return to the question of the sensitivity of Two-Sided L-BFGS to its $[\epsilon, M]$ geometric envelope. To assess sensitivity to the safeguard thresholds $[\epsilon, M]$, we perform a two-way $5 \times 5$ parameter sweep on the $N = 64$ Ginzburg--Landau problem ($n = 8{,}192$, $m = 10$) over $\epsilon \in \{10^{-2}, 10^{-4}, 10^{-6}, 10^{-8}, 10^{-10}\}$ and $M \in \{10^2, 10^4, 10^6, 10^8, 10^{10}\}$.

\begin{table}[H]
\centering
\caption{Two-way ablation sweep for Two-Sided L-BFGS on the 2D Ginzburg--Landau benchmark ($N = 64$, $n = 8{,}192$, $m = 10$). We report iterations ($K$), wall-clock time, peak empirical condition number $\max_k \kappa_2(H_{k+1})$, skip rate, and last skipped iteration $K_0$ (``---'' indicates no skipped updates).}
\label{tab:gl_ablation}
\renewcommand{\arraystretch}{1.15}
\resizebox{\textwidth}{!}{%
\begin{tabular}{@{}ccrrrrr@{}}
\toprule
$\epsilon$ & $M$ & Iters ($K$) & Time (s) & $\max_k \kappa_2(H_{k+1})$ & Skip (\%) & Last Skip $K_0$ \\
\midrule
$10^{-2}$ & $10^{2}$  & 748 & 19.49 & $6.73 \times 10^3$ & 4.9\% & 223 \\
$10^{-2}$ & $10^{4}$  & 748 & 27.34 & $6.73 \times 10^3$ & 4.9\% & 223 \\
$10^{-2}$ & $10^{6}$  & 748 & 20.08 & $6.73 \times 10^3$ & 4.9\% & 223 \\
$10^{-2}$ & $10^{8}$  & 748 & 17.58 & $6.73 \times 10^3$ & 4.9\% & 223 \\
$10^{-2}$ & $10^{10}$ & 748 & 17.72 & $6.73 \times 10^3$ & 4.9\% & 223 \\
\midrule
$10^{-4}$ & $10^{2}$  & 660 & 15.46 & $3.02 \times 10^4$ & 0.0\% & --- \\
$10^{-4}$ & $10^{4}$  & 660 & 15.48 & $3.02 \times 10^4$ & 0.0\% & --- \\
$10^{-4}$ & $10^{6}$  & 660 & 17.94 & $3.02 \times 10^4$ & 0.0\% & --- \\
$10^{-4}$ & $10^{8}$  & 660 & 16.15 & $3.02 \times 10^4$ & 0.0\% & --- \\
$10^{-4}$ & $10^{10}$ & 660 & 15.49 & $3.02 \times 10^4$ & 0.0\% & --- \\
\midrule
$10^{-6}$ & $10^{2}$  & 660 & 15.81 & $3.02 \times 10^4$ & 0.0\% & --- \\
$10^{-6}$ & $10^{4}$  & 660 & 15.61 & $3.02 \times 10^4$ & 0.0\% & --- \\
$10^{-6}$ & $10^{6}$  & 660 & 15.60 & $3.02 \times 10^4$ & 0.0\% & --- \\
$10^{-6}$ & $10^{8}$  & 660 & 15.50 & $3.02 \times 10^4$ & 0.0\% & --- \\
$10^{-6}$ & $10^{10}$ & 660 & 17.06 & $3.02 \times 10^4$ & 0.0\% & --- \\
\midrule
$10^{-8}$ & $10^{2}$  & 660 & 16.83 & $3.02 \times 10^4$ & 0.0\% & --- \\
$10^{-8}$ & $10^{4}$  & 660 & 15.77 & $3.02 \times 10^4$ & 0.0\% & --- \\
$10^{-8}$ & $10^{6}$  & 660 & 15.49 & $3.02 \times 10^4$ & 0.0\% & --- \\
$10^{-8}$ & $10^{8}$  & 660 & 15.75 & $3.02 \times 10^4$ & 0.0\% & --- \\
$10^{-8}$ & $10^{10}$ & 660 & 15.86 & $3.02 \times 10^4$ & 0.0\% & --- \\
\midrule
$10^{-10}$ & $10^{2}$  & 660 & 15.61 & $3.02 \times 10^4$ & 0.0\% & --- \\
$10^{-10}$ & $10^{4}$  & 660 & 15.56 & $3.02 \times 10^4$ & 0.0\% & --- \\
$10^{-10}$ & $10^{6}$  & 660 & 18.33 & $3.02 \times 10^4$ & 0.0\% & --- \\
$10^{-10}$ & $10^{8}$  & 660 & 15.30 & $3.02 \times 10^4$ & 0.0\% & --- \\
$10^{-10}$ & $10^{10}$ & 660 & 15.51 & $3.02 \times 10^4$ & 0.0\% & --- \\
\bottomrule
\end{tabular}%
}
\end{table}

\begin{figure}[H]
    \centering
    \includegraphics[width=1\linewidth]{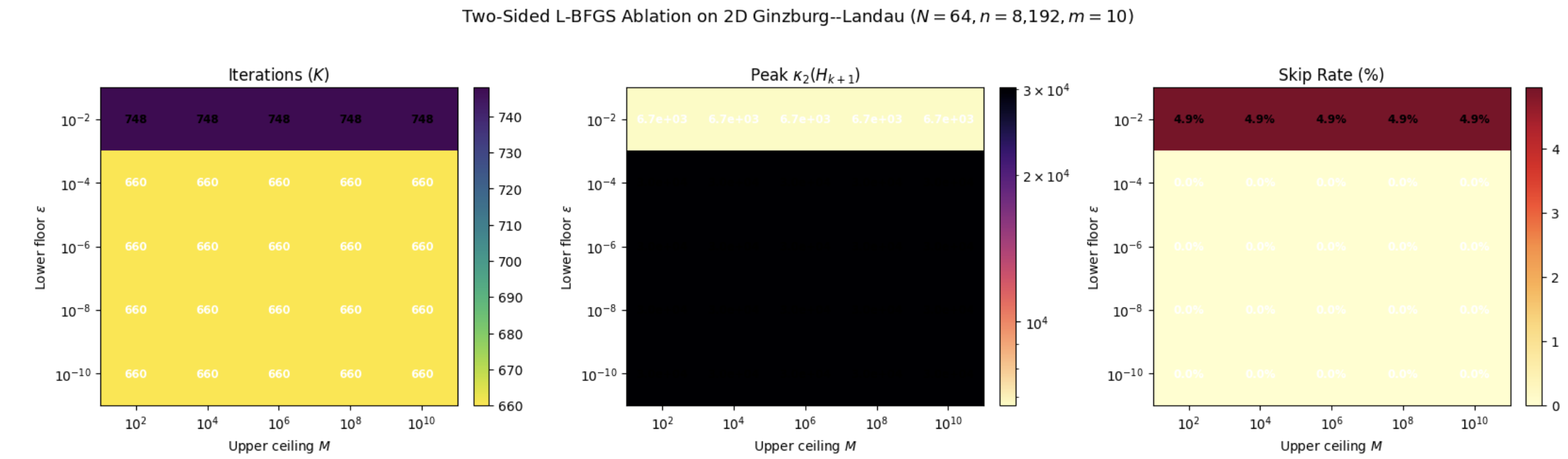}
    \caption{Heatmaps of ablation studies conducted for Two-Sided L-BFGS on 2D Ginzberg-Landau, testing over $\epsilon \in \{10^{-2}, 10^{-4}, 10^{-6}, 10^{-8}, 10^{-10}\}$ and $M \in \{10^2, 10^4, 10^6, 10^8, 10^{10}\}$. $\epsilon = 10^{-2}$ appears to be a bifurcation point, whereby the geometric envelope safeguard activates.}
\end{figure}

\section{Discussion}

We further formalized, provided explicit convergence rates and other theoretical guarantees for, and demonstrated the utility of Two-Sided L-BFGS for scientific computing practitioners. By preventing both near-zero curvature collapse and explosive curvature spikes from entering the memory buffer, the method maintains uniform spectral conditioning of the inverse Hessian approximation while preserving the $O(mn)$ per-iteration cost of standard L-BFGS. Our numerical experiments across two complementary non-convex regimes substantiate both the robustness and practical utility of the approach:

\begin{itemize}
    \item \emph{Zero-overhead parity on smooth PDE regimes.} On the gauge-invariant 2D Ginzburg--Landau vortex lattice problem ($n = 8{,}192$ to $131{,}072$), all secant pairs remained strictly within $[\epsilon, M] = [10^{-6}, 10^6]$. Two-Sided L-BFGS incurred zero skipped updates ($K_0 = \text{``---''}$) and zero line-search stagnations, matching Oren--Spedicato and Li--Fukushima L-BFGS identically while outperforming Hager--Zhang conjugate gradient, which failed to converge within $5{,}000$ iterations on all meshes.
    \item \emph{Active conditioning control in singular regimes.} On 3D Lennard--Jones clusters ($N_a \in \{13, 25, 38, 55\}$), Two-Sided L-BFGS again matched standard baselines whenever curvature stayed inside $[\epsilon, M]$ ($N_a = 13, 25$), and consistently located deeper energy minima than HZ-CG across all cluster sizes. When both safeguard bounds were simultaneously breached at $N_a = 38$, filtering just a small fraction of extreme curvature pairs reduced the peak empirical condition number $\max_k \kappa_2(H_{k+1})$ by $45\times$ (from $6.84 \times 10^{15}$ to $1.50 \times 10^{14}$) and achieved the fastest wall-clock convergence.
    \item \emph{Insensitivity to safeguard tuning.} A two-way $5 \times 5$ ablation sweep on the $N = 64$ Ginzburg--Landau problem revealed a broad robustness plateau spanning $\epsilon \le 10^{-4}$ and eight orders of magnitude in $M \in [10^2, 10^{10}]$, with identical performance across $20$ of the $25$ configurations. Even under the most aggressive lower floor ($\epsilon = 10^{-2}$), filtering stopped early at $K_0 = 223$ ($4.9\%$ skips) and reduced peak conditioning by $4.5\times$ at modest iteration overhead ($+13.3\%$), directly confirming our eventual envelope acceptance guarantee.
\end{itemize}

\noindent
Promising directions for future work include developing adaptive, problem-scaled rules for selecting $(\epsilon, M)$ dynamically from early gradient or curvature estimates, extending the two-sided safeguard to stochastic and trust-region quasi-Newton settings, and coupling the method with domain-specific preconditioners for large-scale multi-physics simulations where severe ill-conditioning arises naturally.

\section*{AI Use Statement}

Google Gemini (4 Hydrogen, Helium) were used to polish writing, write first drafts of the Python code for the numerical results, assist with literature review, and format BibTeX citations. We have reviewed all AI-assisted work. The author takes responsibility for all content.

\end{document}